\documentclass[preprint,12pt]{elsarticle}
\AtBeginDocument{\emergencystretch=3em}
\usepackage{graphicx}
\usepackage{subfigure}
\usepackage{amssymb}
\usepackage{amsmath}
\usepackage{amsthm}
\usepackage{color}
\definecolor{revblue}{rgb}{0,0.2,0.9}
\usepackage{amsfonts}
\usepackage{eepic}
\usepackage{amscd}
\usepackage{pifont,natbib,geometry,fleqn,txfonts}
\DeclareMathAlphabet{\mathcal}{OMS}{cmsy}{m}{n}

\newtheorem{theorem}{Theorem}[section]

\newtheorem{proposition}{Proposition}[section]
\newtheorem{lemma}{Lemma}[section]

\begin{document}

\title{Convergence analysis of a conservative reaction-diffusion system with unequal diffusion coefficients and $\min$-type nonlinearity}

\author[just]{Jie Ding}
\ead{jieding@just.edu.cn}

\author[yz]{Zhi~Ling}
\ead{zhling@yzu.edu.cn}

\author[js]{Jun Wang}
\ead{wangmath2011@126.com}

\address[just]{School of Computer Science, Jiangsu University of Science and Technology, Zhenjiang 212100, China}

\address[yz]{School of Mathematics, Yangzhou University, Yangzhou  225002, China} 

\address[js]{School of Mathematics, Jiangsu University,
	Zhenjiang 212013, China}

\begin{abstract}
This paper presents the uniform convergence of the solution to the constant equilibrium at an exponential rate, for a six-species conservative reaction--diffusion system with \emph{unequal} diffusion coefficients and a $\min$-type nonlinearity.

 The convergence proof is based on a weighted floor function whose spatial minimum is non-decreasing in time. Heat-kernel lower bounds, combined with the translation invariance of the one-parameter equilibrium ray, yield a fixed-time contraction of the gap between the floor and the equilibrium flux, hence its exponential decay. A compactness--uniqueness argument then upgrades this to uniform convergence of all six components. This mechanism does not rely on equal diffusion coefficients and thereby extends the earlier equal-diffusion result to the unequal case. 
\end{abstract}


\maketitle

\section{Introduction and main result}

%
%

Let $\Omega\subset\mathbb R^n$ ($n\ge 1$) be a bounded connected domain with smooth boundary. In this paper we consider the following conservative reaction--diffusion system: 
\begin{equation}\label{eq:ChFA-Model-XY-PDEs}
\left\{
\begin{aligned}
\partial_t u_1 -D_1\Delta u_1 &=-a_1\min\{u_1,v_1\}+a_2\min\{u_2,v_4\},\\
\partial_t u_2 -D_2\Delta u_2 &=a_1\min\{u_1,v_1\}-a_2\min\{u_2,v_4\},\\
\partial_t v_1-D_3\Delta v_1 &=-a_1\min\{u_1,v_1\}-c_1v_1+c_2v_2,\\
\partial_t v_2-D_4\Delta v_2 &=-c_2v_2+c_1v_1+a_2\min\{u_2,v_4\},\\
\partial_t v_3-D_5\Delta v_3 &=-c_3v_3+c_4v_4+a_1\min\{u_1,v_1\},\\
\partial_t v_4-D_6\Delta v_4 &=-a_2\min\{u_2,v_4\}-c_4v_4+c_3v_3,
\end{aligned}
 \right.
\end{equation}
with the following null Neumann boundary condition and initial conditions:
\begin{equation}\label{eq:PDEs-Boundary}
      \partial_\eta u_1 =\partial_\eta u_2=\partial_\eta v_1=\partial_\eta v_2=\partial_\eta v_3=\partial_\eta v_4=0, \quad (x,t)\in\partial \Omega\times (0,\infty).
\end{equation}
\begin{equation}\label{eq:PDEs-Initial}
u_i(x,0)=\phi_i(x)>0,\ v_j(x,0)=\psi_j(x)>0,\quad x\in\Omega, \ i=1,2,\ j=1,2,3,4.
\end{equation}
Here $\partial_t$ and $\partial_\eta$ denote $\frac{\partial}{\partial t}$ and $\frac{\partial}{\partial\eta}$ respectively, where $\eta$ is the outward unit normal on $\partial\Omega$. The parameters $a_i$ ($i=1,2$), $c_j$ ($j=1,\cdots,4$) and the diffusion coefficients $D_k$ ($k=1,\cdots,6$) are positive constants. 
	Throughout, the initial data  $\phi_i(x), \psi_j(x)$ are continuous and positive on $\bar\Omega$.
For a detailed introduction to this system and its background, we refer to~\cite{Jie-AMM2013}. 
Throughout this paper, $\mathbf w=(u_1,u_2,v_1,v_2,v_3,v_4)^{\mathsf T}\in\mathbb R^6$ denotes the solution vector, and $\mathbf R:\mathbb R^6\to\mathbb R^6$, $\mathbf R(\mathbf w)=\bigl(R_1(\mathbf w),\cdots,R_6(\mathbf w)\bigr)^{\mathsf T}$, denotes the reaction part of system (\ref{eq:ChFA-Model-XY-PDEs}), so that the system reads 
\begin{equation}\label{eq:system-vector-form}
	\partial_t\mathbf w-\mathbf D\Delta\mathbf w=\mathbf R(\mathbf w)
\end{equation}	
with $\mathbf D=\mathrm{diag}(D_1,\cdots,D_6)$.

In the equal-diffusion case $D_1=\cdots=D_6$, the system (\ref{eq:ChFA-Model-XY-PDEs})--(\ref{eq:PDEs-Initial}) admits a unique constant equilibrium
\[
\mathbf w^*=(u_1^*,u_2^*,v_1^*,v_2^*,v_3^*,v_4^*),
\]
and the solution converges uniformly to $\mathbf w^*$ as $t\to\infty$, see~\cite{Ding2024-JMAA}.

In various fields such as chemistry, biology, ecology as well as mobile networks, conservative reaction-diffusion systems are intensively studied~\cite{Ding2024-JMAA, Louyuan2023-JDE, Mass-conservation-JDE2018, Martcheva2017-DCDS-B, JimboMorita, Pengrui2012-Nonlinearity, Pengrui2009-Nonlinear-Analysis, PhysRevE2007}, usually focusing on steady-state analysis and global attractivity.
However, convergence or global attractivity is mainly proved in the case of equal diffusion coefficients~\cite{Ding2024-JMAA, Louyuan2023-JDE, Martcheva2017-DCDS-B}.
Except for some particular systems~\cite{Pengrui2012-Nonlinearity, Pengrui2009-Nonlinear-Analysis, Fellner2017-Kinetic-Related-Models,DesvillettesFellnerTang2017,Ding2025}, the global attractor problem in the situation of unequal diffusion coefficients remains open in general, which has also been pointed out in~\cite{Louyuan2023-yanghou}. 

In this paper, we mainly address the global attractivity problem of system~(\ref{eq:ChFA-Model-XY-PDEs})--(\ref{eq:PDEs-Initial}) with unequal diffusion coefficients. 
The existence and uniqueness of the solution follow from the method of~\cite{Jie-AMM2013}. Our main result is the following.
\begin{theorem}\label{thm:main-convergence}
Let $\mathbf w(x,t)$ be the solution of system (\ref{eq:ChFA-Model-XY-PDEs})--(\ref{eq:PDEs-Initial}). Then $\mathbf w(x,t)$ converges to $\mathbf w^*$ uniformly on
$\bar\Omega$ as time tends to infinity. 
\end{theorem}

We prove Theorem~\ref{thm:main-convergence} in the next section. 
The core idea of the proof is as follows. Exploiting the structure that the reaction terms are invariant under translations along the equilibrium ray $\mathbf b_m$, we construct a common weighted floor $F(\mathbf w)$ for the reaction rates, whose spatial minimum $m(t)=\inf_x F(\mathbf w(\cdot,t))$ is non-decreasing in time by the invariant-region principle, and is capped from above by the equilibrium flux $J^*$ determined by the conserved quantities. An explicit heat-kernel lower bound converts the conserved masses into pointwise lower bounds, so that over a reaction cycle of fixed length the gap $\chi(s)=J^*-m(s)$ between the floor and the equilibrium flux shrinks by a fixed proportion, which drives the floor up to its limiting value $J^*$. 
A compactness--uniqueness argument upgrades convergence of the floor to uniform convergence of all six components.

In addition, the solution convergence to the equilibrium will be further proved at an exponential rate.
\begin{theorem}\label{thm:main-convergence-exp}
	Let $\mathbf w(x,t)$ be the solution of system (\ref{eq:ChFA-Model-XY-PDEs})--(\ref{eq:PDEs-Initial}), 
	then  there are a rate $\gamma>0$, depending on $a_i$, $c_j$, $\mathbf D$, $\Omega$ and on $\mathbf w^{*}$, and a constant $C\ge1$, depending in addition on $\mathbf w(\cdot,0)$, such that 	
\begin{equation}\label{eq:thm2-formula}
		\|\mathbf w(\cdot,t)-\mathbf w^{*}\|_{L^{\infty}(\Omega)}\le C\,\|\mathbf w(\cdot,0)-\mathbf w^{*}\|_{L^{\infty}(\Omega)}\,e^{-\gamma t}\qquad(t\ge0).
	\end{equation}

\end{theorem}

The proofs of  Theorem~\ref{thm:main-convergence} and~\ref{thm:main-convergence-exp} will be presented in the following two sections respectively. After that, numerical experiments will be illustrated, before we conclude the paper.

\section{Proof of Theorem~\ref{thm:main-convergence}}

\subsection{Conservation laws and the constant equilibrium}

We first collect the conservation laws. Because they are obtained by integration, they remain valid for arbitrary diffusion coefficients.

\begin{lemma}\label{lem:conservation-noneq}
The solution $\mathbf w$ of system~(\ref{eq:ChFA-Model-XY-PDEs})--(\ref{eq:PDEs-Initial}) satisfies, for all $t>0$,
\begin{equation}\label{eq:cons-MN}
\int_\Omega \sum_{i=1}^2u_i\,\mathrm{d}x = M_0|\Omega|,\quad
\int_\Omega \sum_{j=1}^4v_j\,\mathrm{d}x = N_0|\Omega|, \quad \int_\Omega (u_1+v_3+v_4)\,\mathrm{d}x = P_0|\Omega|,
\end{equation}
where 
\begin{equation}\label{eq:cons-constants}
M_0=\frac{1}{|\Omega|}\int_\Omega \sum_{i=1}^2\phi_i\,\mathrm{d}x,\quad
N_0=\frac{1}{|\Omega|}\int_\Omega \sum_{i=1}^4\psi_i\,\mathrm{d}x,\quad
P_0=\frac{1}{|\Omega|}\int_\Omega(\phi_1+\psi_3+\psi_4)\,\mathrm{d}x .
\end{equation}
\end{lemma}

\begin{proof} The proof is trivial and thus omitted.
\end{proof}

The three conservation laws in Lemma~\ref{lem:conservation-noneq} can be written concisely as
\begin{equation}\label{eq:cons-matrix}
\int_\Omega \mathcal{C}\,\mathbf w\,\mathrm{d}x = \mathcal{C}\,\mathbf w^{*}\,|\Omega|,
\qquad
\mathcal{C}=\begin{pmatrix}
1 & 1 & 0 & 0 & 0 & 0\\
0 & 0 & 1 & 1 & 1 & 1\\
1 & 0 & 0 & 0 & 1 & 1
\end{pmatrix},
\end{equation}
with
\begin{equation*}\label{eq:def-S}
	\ker\mathcal{C}=\bigl\{\boldsymbol\xi=(\xi_1,\cdots,\xi_6)^{\mathsf T}\in\mathbb R^6:\ \xi_1+\xi_2=0,\ \xi_3+\xi_4+\xi_5+\xi_6=0,\ \xi_1+\xi_5+\xi_6=0\bigr\}.
\end{equation*}
Clearly, $\mathbf R(\mathbf w)\in\ker\mathcal{C}$ for every $\mathbf w$, i.e., the reaction leaves the cosets of $\ker\mathcal{C}$ invariant. The constant equilibrium $\mathbf w^{*}=(u_1^{*},u_2^{*},v_1^{*},v_2^{*},v_3^{*},v_4^{*})$ is determined by $\mathbf R(\mathbf w^{*})=0$ together with $\mathcal{C}\mathbf w^{*}=(M_0,N_0,P_0)^{\mathsf T}$. Its existence and uniqueness are established in~\cite[Section~3]{Ding2024-JMAA} and carry over verbatim to the unequal case (the equilibrium is the same constant).

\subsection{Uniform boundedness}

\begin{lemma}\label{lem:bounded}
 The solution $\mathbf w$ of system (\ref{eq:ChFA-Model-XY-PDEs})--(\ref{eq:PDEs-Initial}) is positive and bounded above: there is a constant $M>0$ such that
\[
0<u_i(x,t),\,v_j(x,t)\le M,\qquad (x,t)\in\Omega\times[0,\infty),\quad i=1,2,\ j=1,\cdots,4 .
\] 
\end{lemma}

\begin{proof}
 (i). Each component of (\ref{eq:system-vector-form}) satisfies a supersolution inequality 
\[
\partial_t w_i-D_i\Delta w_i+\kappa_i w_i\ge 0,
\]
with positive coefficients
\[
\kappa_1=a_1,\quad \kappa_2=a_2,\quad \kappa_3=a_1+c_1,\quad \kappa_4=c_2,\quad \kappa_5=c_3,\quad \kappa_6=a_2+c_4 .
\]
Indeed, for $u_1$,
\[
\partial_t u_1-D_1\Delta u_1+a_1u_1
=a_1\bigl(u_1-\min\{u_1,v_1\}\bigr)+a_2\min\{u_2,v_4\}\ge0,
\]
and the remaining five components follow from the corresponding nonnegative expressions
\[
a_2\bigl(u_2-\min\{u_2,v_4\}\bigr)+a_1\min\{u_1,v_1\},\quad
a_1\bigl(v_1-\min\{u_1,v_1\}\bigr)+c_2v_2,
\]
\[
c_1v_1+a_2\min\{u_2,v_4\}, \quad 
c_4v_4+a_1\min\{u_1,v_1\},\quad
a_2\bigl(v_4-\min\{u_2,v_4\}\bigr)+c_3v_3 .
\]
On each face $w_i=0$ of the non-negative orthant $\{\mathbf w\ge\mathbf 0\}$ these inequalities reduce to $\partial_tw_i-D_i\Delta w_i=R_i\ge0$, i.e.\ the reaction field points into $\{\mathbf w\ge\mathbf 0\}$ on its boundary (the same computation as Lemma~\ref{lem:invariance} with $m=0$). Since the diffusion is diagonal and the boundary conditions are of Neumann type, the invariant-region principle~\cite{ChuehConleySmoller1977,Smoller1994} gives $\mathbf w\ge\mathbf 0$ for all $t>0$, and the strong maximum principle (positive initial data on the connected domain $\Omega$) upgrades this to $\mathbf w>\mathbf 0$ for $t>0$.

(ii). From positivity and the conservation laws, for $i=1,2$ and $j=1,2,3,4$,
\[
0\le\int_\Omega u_i\,\mathrm dx\le M_0|\Omega|,\qquad
0\le\int_\Omega v_j\,\mathrm dx\le N_0|\Omega|.
\]
Thus $\sup_{t\ge0}\|\mathbf w(\cdot,t)\|_{L^1(\Omega)}\le C(M_0,N_0,|\Omega|)$, i.e., $\mathbf w$ is uniformly $L^1$-bounded.

\par The reaction is Lipschitz with $\mathbf R(\mathbf 0)=\mathbf 0$ and satisfies the componentwise linear growth bound
\[
\begin{gathered}|R_i(\mathbf w)|\le C_0\sum_{j=1}^6 w_j\quad(i=1,\ldots,6), \quad C_0=\max\{a_1,a_2,a_1{+}c_1,c_2,c_3,a_2{+}c_4\}.\end{gathered}
\]
To obtain a uniform bound, let $E$ be the $6\times6$ matrix all of whose entries equal one, let $L=C_0E$, and let $S(t)$ be the Neumann semigroup generated by $\mathbf D\Delta+L$. Positivity and comparison for this cooperative linear system give
\[
0\le\mathbf w(s+h)\le S(h)\mathbf w(s),\qquad s\ge0,\ h>0.
\]
For every fixed $h>0$, $S(h)$ is bounded from $L^1$ to $L^\infty$. Here is a direct justification in arbitrary dimension. The diagonal heat semigroup has the usual $L^p$--$L^q$ bound of order $t^{-n(1/p-1/q)/2}$ on $0<t\le1$.  Bounded matrix perturbation first gives an $L^p$--$L^p$ bound for $S(t)$: since $S(t)=e^{t\mathbf D\Delta}+\int_0^t e^{(t-s)\mathbf D\Delta}LS(s)\,\mathrm ds$ and $e^{t\mathbf D\Delta}$ is a contraction on $L^p(\Omega)$ for every $1\le p\le\infty$, Gronwall's inequality yields $\|S(t)\|_{L^p\to L^p}\le e^{\|L\|t}$, $t\ge0$.  Its Duhamel formula then gives an $L^p$--$L^q$ bound whenever $n(1/p-1/q)/2<1$. Choosing finitely many exponents from $1$ to $\infty$ with this property and using the semigroup property at equally spaced positive times proves the asserted fixed-time smoothing. Thus, choosing $h=\min\{1,T_0\}$ and using the conserved $L^1$ bound,
\[
\sup_{t\ge T_0}\|\mathbf w(t)\|_\infty
\le C(T_0;a_i,c_j,D_k,\Omega)(M_0+N_0)|\Omega|.
\]
In particular this bound is uniform over initial data in a fixed mass class.
 Combining this with the boundedness on the finite interval $[0,T_0]$ (a classical solution of a Lipschitz system) gives the uniform bound for all $t\ge0$.
\end{proof}

\subsection{The equilibrium ray and the translation identity}

At the constant equilibrium $\mathbf w^*=(u_1^*,u_2^*,v_1^*,v_2^*,v_3^*,v_4^*)$ the two coupled $\min$-reactions carry the same flux, which we denote by
\begin{equation}\label{eq:def-J}
J^*:=a_1\min\{u_1^*,v_1^*\}=a_2\min\{u_2^*,v_4^*\}>0 .
\end{equation}
The equality follows from the first equation of (\ref{eq:ChFA-Model-XY-PDEs}) at equilibrium, $R_1(\mathbf w^*)=0$ (equivalently, from the second). Associated with this flux is a one-parameter ray of equilibria of the reaction, which plays the role of a movable ``floor'' in what follows. 
For every $m\ge0$, define $\mathbf b_m=(b_{m,1},\cdots,b_{m,6})^{\mathsf T}$ by
\begin{equation}\label{eq:def-bm-0}
	\mathbf{b}_{m}:	=
	\left(
	\frac{m}{a_{1}},\;
	\frac{m}{a_{2}},\;
	\frac{m}{a_{1}},\;
	\frac{m\bigl(1+c_{1}/a_{1}\bigr)}{c_{2}},\;
	\frac{m\bigl(1+c_{4}/a_{2}\bigr)}{c_{3}},\;
	\frac{m}{a_{2}}
	\right)^{\mathsf{T}}. 
\end{equation}
For convenience, it is denoted by 
\begin{equation}\label{eq:def-bm}
	\mathbf{b}_{m}
	=
	\left(
	\frac{m}{a_{1}},\;
	\frac{m}{a_{2}},\;
	\frac{m}{a_{1}},\;
	\frac{m}{\alpha},\;
	\frac{m}{\beta},\;
	\frac{m}{a_{2}}
	\right)^{\mathsf{T}}, 
\end{equation}
where
\begin{equation}\label{eq:def-alpha-beta}
	\alpha=\frac{a_{1}c_{2}}{a_{1}+c_{1}},
	\qquad
	\beta =\frac{a_{2}c_{3}}{a_{2}+c_{4}} .
\end{equation}
The solutions of the system are invariant under translation by $\mathbf{b}_m$:
if $\mathbf w$ is a solution of the system, then so is
$\mathbf{w}+\mathbf{b}_m$, provided the initial condition is translated by $\mathbf{b}_m$ accordingly.
This has been pointed out in Proposition~4.1 of~\cite{Ding2024-JMAA}. Indeed, the following identity holds.
\begin{lemma}[Translation identity]\label{lem:translation}
For every $m\ge0$ and every $Z\in\mathbb R^6$,
\begin{equation}\label{eq:translation}
\mathbf R(\mathbf b_m+Z)=\mathbf R(Z).
\end{equation}
In particular $\mathbf R(\mathbf b_m)=\mathbf 0$ for all $m\ge0$.
\end{lemma}

\begin{proof}
	Write $Z=(z_1,\cdots,z_6)^{\mathsf T}$. At $\mathbf b_m+Z$ we have $u_1=\tfrac m{a_1}+z_1$, $u_2=\tfrac m{a_2}+z_2$, $v_1=\tfrac m{a_1}+z_3$, $v_2=\tfrac{m(1+c_1/a_1)}{c_2}+z_4$, $v_3=\tfrac{m(1+c_4/a_2)}{c_3}+z_5$ and $v_4=\tfrac m{a_2}+z_6$. Consequently
	\[
	\min\{u_1,v_1\}=\tfrac{m}{a_1}+\min\{z_1,z_3\},\qquad
	\min\{u_2,v_4\}=\tfrac{m}{a_2}+\min\{z_2,z_6\},
	\]
	while the linear terms read $c_1v_1=c_1\tfrac m{a_1}+c_1z_3$, $c_2v_2=m(1+\tfrac{c_1}{a_1})+c_2z_4$, $c_3v_3=m(1+\tfrac{c_4}{a_2})+c_3z_5$ and $c_4v_4=c_4\tfrac m{a_2}+c_4z_6$. Substituting into the six components of $\mathbf R$ (\ref{eq:ChFA-Model-XY-PDEs}), all $m$-terms cancel pairwise: for instance
	\begin{equation}
		\begin{aligned}
			R_1(\mathbf b_m+Z)&=-a_1\big(\tfrac m{a_1}+\min\{z_1,z_3\}\big)+a_2\big(\tfrac m{a_2}+\min\{z_2,z_6\}\big)\\
			&=-a_1\min\{z_1,z_3\}+a_2\min\{z_2,z_6\}=R_1(Z).
		\end{aligned}
	\end{equation}
	Similarly, $R_i(\mathbf b_m+Z) =R_i(Z), i=2,3,\cdots,6$. 
	Taking $Z=\mathbf 0$ gives $\mathbf R(\mathbf b_m)=\mathbf R(\mathbf 0)=\mathbf 0$.
\end{proof}

 \subsection{The common floor and its invariance}

For solution $\mathbf w=(u_1,u_2,v_1,v_2,v_3,v_4)^{\mathsf T}$, also denoted by 
$\mathbf w=(w_1,w_2,w_3,w_4,w_5,w_6)^{\mathsf T}$,
define the \emph{weighted floor} 
\begin{equation}\label{eq:def-F}
F(\mathbf w):=\min\big\{a_1u_1,\ a_1v_1,\ a_2u_2,\ a_2v_4,\ \alpha v_2,\ \beta v_3\big\}=\min_{i=1,2,\cdots,6}\left\{\frac{w_i}{b_{1,i}}\right\},
\end{equation}
with $\alpha,\beta$ as in (\ref{eq:def-alpha-beta}).  
 It is easy to see that the function $F$ is concave, being the minimum of the six linear functions in~\eqref{eq:def-F}.

By construction \eqref{eq:def-bm}, $\alpha b_{m,4}=\beta b_{m,5}=m$, hence $F(\mathbf b_m)=m$ for every $m\ge0$, and
\begin{equation}\label{eq:box}
F(\mathbf w)\ge m \iff \mathbf w\ge \mathbf b_m.
\end{equation}
That is, $F(\mathbf w)\ge F(\mathbf b_m) \iff \mathbf w\ge \mathbf b_m.$
Hereafter, inequalities between vectors are understood componentwise.

\begin{lemma}[Positive invariance of the floor]\label{lem:invariance}
	For each $m\ge0$ the box 
\[
\mathcal{B}_m:=\{F(\mathbf w)\ge m\}=\{\mathbf w\ge\mathbf b_m\}=\bigcap_{i=1}^{6}\{w_i\ge b_{m,i}\}
\]
is positively invariant under the reaction field $\mathbf R$, i.e., $R_i\ge0$ on the facet $\{w_i=b_{m,i}\}\cap \mathcal{B}_m$ for every $i$.
\end{lemma}

\begin{proof}
Suppose $\mathbf w=(w_1,w_2,w_3,w_4,w_5,w_6)=(u_1,u_2,v_1,v_2,v_3,v_4)$ belongs to the box and lies on the face $w_i=b_{m,i}$. $\mathbf w\ge\mathbf b_m$ implies
\begin{equation}\label{eq:inv-lb}
a_1u_1\ge m,\quad a_2u_2\ge m,\quad a_1v_1\ge m,\quad
\alpha v_2\ge m,\quad \beta v_3\ge m,\quad a_2v_4\ge m .
\end{equation}
Therefore,
\begin{equation}\label{eq:inv-der}
\begin{aligned}
a_1\min\{u_1,v_1\}\ge m,&\qquad a_2\min\{u_2,v_4\}\ge m,\\
c_2v_2\ge m\Bigl(1+\frac{c_1}{a_1}\Bigr),&\qquad
c_3v_3\ge m\Bigl(1+\frac{c_4}{a_2}\Bigr).
\end{aligned}
\end{equation}
It remains to check that $R_i\ge0$ on every face $w_i=b_{m,i}$.  

(I). On $\left\{w_1=b_{m,1}\right\}$, $\min\{u_1,v_1\}\le u_1=w_1=b_{m,1}=m/a_1$, hence $a_1\min\{u_1,v_1\}\le m$, whereas $a_2\min\{u_2,v_4\}\ge m$ by \eqref{eq:inv-der}, so
\[
R_1=-a_1\min\{u_1,v_1\}+a_2\min\{u_2,v_4\}\ge -m+m=0 .
\]

(II). On $\left\{w_2=b_{m,2}\right\}$, $\min\{u_2,v_4\}\le u_2=w_2=b_{m,2}=m/a_2$. Since $a_2\min\{u_2,v_4\}\le m$ and $a_1\min\{u_1,v_1\}\ge m$ by \eqref{eq:inv-der}, we have
\[
R_2=a_1\min\{u_1,v_1\}-a_2\min\{u_2,v_4\}\ge m-m=0 .
\]

(III). On $\left\{w_3=b_{m,3}\right\}$, $\min\{u_1,v_1\}\le v_1=w_3=b_{m,3}=m/a_1$, thus $a_1\min\{u_1,v_1\}\le m$; moreover $c_1v_1=c_1m/a_1$, while $c_2v_2\ge m(1+c_1/a_1)$ by \eqref{eq:inv-der}. So
\[
R_3=-a_1\min\{u_1,v_1\}-c_1v_1+c_2v_2
\ge -m-c_1\frac{m}{a_1}+m\Bigl(1+\frac{c_1}{a_1}\Bigr)=0 .
\]

(IV). On $\left\{w_4=b_{m,4}\right\}$, $c_2v_2=m(1+c_1/a_1)$; moreover $v_1\ge b_{m,3}=m/a_1$, so $c_1v_1\ge c_1m/a_1$, and $a_2\min\{u_2,v_4\}\ge m$ by \eqref{eq:inv-der}. Hence
\[
R_4=-c_2v_2+c_1v_1+a_2\min\{u_2,v_4\}
\ge -m\Bigl(1+\frac{c_1}{a_1}\Bigr)+c_1\frac{m}{a_1}+m=0 .
\]

(V). On $\left\{w_5=b_{m,5}\right\}$, $c_3v_3=m(1+c_4/a_2)$; moreover $v_4\ge b_{m,6}=m/a_2$, so $c_4v_4\ge c_4m/a_2$, and $a_1\min\{u_1,v_1\}\ge m$ by \eqref{eq:inv-der}. Thus
\[
R_5=-c_3v_3+c_4v_4+a_1\min\{u_1,v_1\}
\ge -m\Bigl(1+\frac{c_4}{a_2}\Bigr)+c_4\frac{m}{a_2}+m=0 .
\]

 (VI). On $\left\{w_6=b_{m,6}\right\}$, $\min\{u_2,v_4\}\le v_4=w_6=b_{m,6}=m/a_2$, so $a_2\min\{u_2,v_4\}\le m$, while $c_4v_4=c_4m/a_2$ and $c_3v_3\ge m(1+c_4/a_2)$ by \eqref{eq:inv-der}. Therefore,
\[
R_6=c_3v_3-c_4v_4-a_2\min\{u_2,v_4\}
\ge m\Bigl(1+\frac{c_4}{a_2}\Bigr)-c_4\frac{m}{a_2}-m=0 .
\]
Since $R_i\ge0$ on every face, the reaction field points inward on the boundary of the box, which is therefore positively invariant.
\end{proof}

As an immediate consequence, we have
\begin{lemma}[Monotonicity of the floor]\label{lem:floor-increasing} 
The floor function
\begin{equation}\label{eq:def-mt}
m(t):=\inf_{x\in\Omega}F(\mathbf w(x,t))
\end{equation}
is non-decreasing in $t$.
\end{lemma}

\begin{proof}
Fix $s\ge0$ and set $m_0:=m(s)=\inf_{x\in\Omega}F(\mathbf w(x,s))$. By the definition of the infimum, $F(\mathbf w(x,s))\ge m_0$ for every $x\in\Omega$, which by \eqref{eq:box} means $\mathbf w(x,s)\ge\mathbf b_{m_0}$, $x\in\Omega$.
Introduce the translated field $\mathbf W:=\mathbf w-\mathbf b_{m_0}$. Since $\mathbf b_{m_0}$ is constant, the translation identity of Lemma~\ref{lem:translation} gives $\mathbf R(\mathbf w)=\mathbf R(\mathbf b_{m_0}+\mathbf W)=\mathbf R(\mathbf W)$, so $\mathbf W$ solves the very same system~\eqref{eq:ChFA-Model-XY-PDEs}, with homogeneous Neumann data, from the nonnegative datum $\mathbf W(x,s)=\mathbf w(x,s)-\mathbf b_{m_0}\ge\mathbf 0$. It therefore suffices to show that the box $\mathcal B_0=\{\mathbf W\ge\mathbf 0\}$ is positively invariant for \eqref{eq:ChFA-Model-XY-PDEs}.

By Lemma~\ref{lem:invariance} with $m=0$, on every facet $W_i=0$ the reaction field points into the box, i.e.\ $R_i\ge0$. Since the diffusion is diagonal and the boundary conditions are of Neumann type, this inward-pointing condition is inherited by the full reaction--diffusion flow (the standard invariant-region/positivity principle~\cite{ChuehConleySmoller1977,Smoller1994}). Consequently,
\[
\mathbf W(x,t)\ge\mathbf 0,\qquad x\in\Omega,\ t\ge s,
\]
that is, $\mathbf w(x,t)\ge\mathbf b_{m_0}$. By \eqref{eq:box}, $F(\mathbf w(x,t))\ge m_0$ for all $x$ and all $t\ge s$. Taking the infimum over $x\in\Omega$,
\[
m(t)=\inf_{x\in\Omega}F(\mathbf w(x,t))\ge m_0=m(s)\qquad(t\ge s).
\]
That is, $m$ is non-decreasing in $t$.
\end{proof}

\begin{lemma}[Conservation upper bound]\label{lem:cons-upper}
 Let $\mathbf w\in\mathbb R^6$ satisfy $\mathbf w\ge\mathbf 0$ and $\mathcal{C}\mathbf w=\mathcal{C}\mathbf w^*$. Then $F(\mathbf w)\le J^*$.
 \end{lemma}

The hypothesis is pointwise, not integrated. For the solution of \eqref{eq:ChFA-Model-XY-PDEs}--\eqref{eq:PDEs-Initial} whose conserved masses are those of $\mathbf w^{*}$, relation~\eqref{eq:cons-matrix} shows that its spatial mean $\bar{\mathbf w}(t):=\tfrac1{|\Omega|}\int_\Omega\mathbf w(y,t)\,\mathrm dy$ satisfies $\mathcal{C}\bar{\mathbf w}(t)=\mathcal{C}\mathbf w^{*}$. It is therefore the mean, and not the solution $\mathbf w(\cdot,t)$ itself, to which Lemma~\ref{lem:cons-upper} is applied.

\begin{proof}
		Let $m=F(\mathbf w)$. By (\ref{eq:box}), $\mathbf w\ge\mathbf b_m$, i.e.,
		\begin{equation}\label{eq:inequality-J}
			w_i\ge b_{m,i}=m\,b_{1,i},\qquad i=1,\cdots,6. 
		\end{equation}
		Notice that $a_1u_1^*,a_1v_1^*,a_2u_2^*,a_2v_4^*\ge J^*$ by (\ref{eq:def-J}), while $R_4(\mathbf w^*)=R_5(\mathbf w^*)=0$ give $c_2v_2^*=c_1v_1^*+J^*$ and $c_3v_3^*=c_4v_4^*+J^*$, whence $\alpha v_2^*\ge J^*$ and $\beta v_3^*\ge J^*$.  Moreover, since $a_1\min\{u_1^*,v_1^*\}=J^*$, at least one of $a_1u_1^*$ and $a_1v_1^*$ equals $J^*$, which gives $F(\mathbf w^*)\le J^*$, the opposite inequality being exactly the six lower bounds.  So
		\begin{equation}\label{eq:Fw=J}
				 \mathbf w^*\ge\mathbf b_{J^*} \quad \text{and} \quad F(\mathbf w^*)=J^*.
		\end{equation}		
	Consider the four conserved sums
		\[
		\varphi_1=u_1+u_2,\quad \varphi_2=u_1+v_3+v_4,\quad \varphi_3=u_2+v_1+v_2,\quad \varphi_4=v_1+v_2+v_3+v_4,
		\]
		whose coefficient vectors are the first, third, first-plus-second-minus-third and second rows of $\mathcal{C}$; hence $\varphi_k(\mathbf w)=\varphi_k(\mathbf w^*)$ for every $\mathbf w$ with $\mathcal{C}\mathbf w=\mathcal{C}\mathbf w^*$. Since $a_1\min\{u_1^*,v_1^*\}=J^*$ and $a_2\min\{u_2^*,v_4^*\}=J^*$, one of the following four alternatives occurs, in each of which the remaining equalities are propagated by $R_4(\mathbf w^*)=R_5(\mathbf w^*)=0$:
		\begin{enumerate}
			\item[(i)] $u_1^*=b_{J^*,1}$ and $u_2^*=b_{J^*,2}$, then $\varphi_1(\mathbf w^*)=J^*(b_{1,1}+b_{1,2})$;
			\item[(ii)] $u_1^*=b_{J^*,1}$ and $v_4^*=b_{J^*,6}$, then $v_3^*=b_{J^*,5}$, so $\varphi_2(\mathbf w^*)=J^*(b_{1,1}+b_{1,5}+b_{1,6})$;
			\item[(iii)] $v_1^*=b_{J^*,3}$ and $u_2^*=b_{J^*,2}$, then $v_2^*=b_{J^*,4}$, so $\varphi_3(\mathbf w^*)=J^*(b_{1,2}+b_{1,3}+b_{1,4})$;
			\item[(iv)] $v_1^*=b_{J^*,3}$ and $v_4^*=b_{J^*,6}$, then $v_2^*=b_{J^*,4}$ and $v_3^*=b_{J^*,5}$, hence
			 $$\varphi_4(\mathbf w^*)=J^*(b_{1,3}+b_{1,4}+b_{1,5}+b_{1,6}).$$
		\end{enumerate}
		In whichever alternative occurs, say (i), inequality \eqref{eq:inequality-J} applied to the indices of $\varphi_1$ yields $\varphi_1(\mathbf w)\ge m\,(b_{1,1}+b_{1,2})$, whereas $\varphi_1(\mathbf w)=\varphi_1(\mathbf w^*)=J^*(b_{1,1}+b_{1,2})$. Since $b_{1,1}+b_{1,2}>0$, we have $m\le J^*$. The other alternatives are identical.
\end{proof}

\subsection{Heat-kernel lower bounds and the mass-to-pointwise estimate}

Let $K_i(t,x,y)$ denote the heat kernel of $D_i\Delta$ with homogeneous Neumann conditions, and $H_i(t)=e^{tD_i\Delta}$ the corresponding semigroup.

\begin{lemma}[Heat-kernel lower bound]\label{lem:kernel}
For each $i\in\{1,\cdots,6\}$ there is $h_i(t)>0$, non-decreasing in $t$, such that
\[
K_i(t,x,y)\ge h_i(t)>0,\qquad \forall\,x,y\in\bar\Omega,\ t>0 .
\]
\end{lemma}

\begin{proof}
Define $h_i(t):=\min_{x,y\in\bar\Omega}K_i(t,x,y)$. For positive times the Neumann heat kernel is continuous on $\bar\Omega\times\bar\Omega$ and strictly positive there, by the interior and boundary maximum principles on a smooth connected domain. Compactness gives $h_i(t)>0$, and conservation of constants gives $h_i(t)|\Omega|\le1$. Moreover,
\[
K_i(t+\varepsilon,x,y)=\int_\Omega K_i(\varepsilon,x,z)K_i(t,z,y)\,dz\ge h_i(t).
\]
Taking the minimum proves that $h_i$ is non-decreasing.
\end{proof}

\begin{lemma}[Mass-to-pointwise estimate]\label{lem:mass}
  Let $\lambda_A,\lambda_B,\mu>0$, $G\in(0,+\infty]$ (a prescribed cap, or saturation level, for $w_B$), and let $w_A,w_B\ge0$ satisfy, on $[s,s+\tau]$, with homogeneous Neumann conditions,
		\[
		(\partial_t-D_A\Delta+\lambda_A)w_A\ge \mu\,\min\{w_B,G\},\qquad
		(\partial_t-D_B\Delta+\lambda_B)w_B\ge 0 ,
		\]
		it being understood that $\min\{w_B,G\}=w_B$ when $G=+\infty$. Then
		\[
		w_A(s+\tau,x)\ge k\,\min\{\bar m_{AB},\, G\},\qquad x\in\Omega ,
		\]
		where $\bar m_{AB}:=\frac{1}{|\Omega|}\int_\Omega(w_A+w_B)(x,s)\,\mathrm dx$ and $k=k(\lambda_A,\lambda_B,\mu,D_A,D_B,\Omega,\tau)>0$. If, in addition, the two differential inequalities above hold on $[s,t]$ and the spatial mean of $w_A+w_B$ is non-decreasing on $[s,t]$ (in particular, when $w_A+w_B$ is conserved), then the same bound holds at time $t$ for every $t\ge s+\tau$, by restarting the argument at $s'=t-\tau$. 
\end{lemma}

\begin{proof}
  Let  $H_A(t)=e^{tD_A\Delta}$ and $H_B(t)=e^{tD_B\Delta}$ denote the heat semigroups, $h_A,h_B$ the lower bounds of Lemma~\ref{lem:kernel}, and $\overline g=\frac{1}{|\Omega|}\int_\Omega g\,\mathrm dx$ the spatial mean. From the second inequality,
  \[
  w_B(\sigma)\ge e^{-\lambda_B(\sigma-s)}H_B(\sigma-s)w_B(s).
  \]
  Substituting into the first inequality and applying the Duhamel formula on $[s,s+\tau]$, then keeping only the contribution of $\sigma\in[s+\tau/4,s+\tau/2]$ (the discarded part of the source is nonnegative), gives
  \[
  \begin{aligned}
  	w_A(s+\tau,x)\ge{}& e^{-\lambda_A\tau}\bigl(H_A(\tau)w_A(s)\bigr)(x)\\
  	&+\mu\int_{s+\tau/4}^{s+\tau/2}e^{-\lambda_A(s+\tau-\sigma)}H_A(s+\tau-\sigma)\min\{w_B(\sigma),G\}\,\mathrm d\sigma .
  \end{aligned}
  \]
  For $\sigma\in[s+\tau/4,s+\tau/2]$ we have $s+\tau-\sigma\in[\tau/2,3\tau/4]$ and $\sigma-s\in[\tau/4,\tau/2]$. Since $h_A,h_B$ are non-decreasing and the semigroups conserve mass,
  \[
  \begin{aligned}
  	H_A(s+\tau-\sigma)f \ge h_A(\tau/2)|\Omega|\,\overline f \qquad \text{for every } f\ge0,  
  \end{aligned}
  \]
  and 	
  $$H_B(\sigma-s)w_B(s) \ge h_B(\tau/4)|\Omega|\,\bar m_B.$$
  Moreover, $e^{-\lambda_A(s+\tau-\sigma)}\ge e^{-\lambda_A\tau}$ and $e^{-\lambda_B(\sigma-s)}\ge e^{-\lambda_B\tau}$. Writing $\bar m_A,\bar m_B$ for the spatial means at time $s$, we obtain
  \[
  \begin{aligned}
  	w_A(s+\tau,x)\ge{}  c_A\bar m_A\\ &{}+\mu\,\tfrac\tau4\,e^{-\lambda_A\tau}h_A(\tau/2)|\Omega|\,\min\Big\{e^{-\lambda_B\tau}h_B(\tau/4)|\Omega|\,\bar m_B,\ G\Big\},
  \end{aligned}
    \]
 where
   $ c_A:=e^{-\lambda_A\tau}h_A(\tau)|\Omega| .$
  Since the Neumann heat kernel has total mass one, $e^{-\lambda_B\tau}h_B(\tau/4)|\Omega|\le1$, so that
  \[
  \min\Big\{e^{-\lambda_B\tau}h_B(\tau/4)|\Omega|\,\bar m_B,\ G\Big\}
  \ge e^{-\lambda_B\tau}h_B(\tau/4)|\Omega|\,\min\{\bar m_B,G\}.
  \]
  Setting
  \[
  c_B:=\mu\,\tfrac\tau4\,e^{-\lambda_A\tau}h_A(\tau/2)|\Omega|\,e^{-\lambda_B\tau}h_B(\tau/4)|\Omega|>0
  \]
  and using $\bar m_A+\bar m_B=\bar m_{AB}$, we obtain
  \[
    \begin{aligned}  
  w_A(s+\tau,x)\ge & c_A\bar m_A+c_B\min\{\bar m_B,G\}\\
  \ge& \min\{c_A,c_B\}\bigl(\bar m_A+\min\{\bar m_B,G\}\bigr)
  \ge \min\{c_A,c_B\}\,\min\{\bar m_{AB},G\},
 \end{aligned}
  \]
  which is the claimed bound with $k:=\min\{c_A,c_B\}>0$. The extension to $t\ge s+\tau$ follows by restarting the argument at $s'=t-\tau$: under the additional hypotheses of the statement $\bar m_{AB}(s')\ge\bar m_{AB}(s)$, so the same bound holds with $\bar m_{AB}(s')$ in place of $\bar m_{AB}(s)$, hence at time $t$. 
\end{proof}

\subsection{Fixed-time contraction of the floor}

\begin{proposition}[Fixed-time contraction]\label{prop:contraction}
Fix $\tau>0$. There is $\vartheta\in(0,1)$, depending only on the data $a_i,c_j,D_k,\Omega$ and $\tau$, such that for every $s\ge0$ with $\chi(s):=J^*-m(s)>0$,
\begin{equation}\label{eq:contraction}
\chi(s+4\tau)\le (1-\vartheta)\,\chi(s).
\end{equation}
As a result, the floor function $  m(t)\to J^*$ exponentially, as $t\to \infty$.
\end{proposition}

\begin{proof}
Fix $s$, set $m=m(s)$ and $\chi=J^*-m>0$, and translate $\mathbf W=\mathbf w-\mathbf b_m$. By Lemma~\ref{lem:translation}, $\mathbf W\ge\mathbf 0$ solves
$
\partial_t\mathbf W-\mathbf D\Delta\mathbf W=\mathbf R(\mathbf W),
$
with homogeneous Neumann conditions. Write $\bar W_j=\frac{1}{|\Omega|}\int_\Omega W_j\,\mathrm dx$.   Since $\mathbf w^*\ge\mathbf b_{J^*}=J^*\mathbf b_1$ (established in the proof of Lemma~\ref{lem:cons-upper}, \eqref{eq:Fw=J}), $\mathcal{C}\bar{\mathbf w}(t)=\mathcal{C}\mathbf w^*$ for every $t$ (by (\ref{eq:cons-matrix})), and $\mathbf b_m=m\mathbf b_1$ is frozen at $m=m(s)$, we have, for every $t\ge s$,
	\begin{equation}\label{eq:CW=cw-b}
	\mathcal{C}\bar{\mathbf W}(t)=\mathcal{C}\bar{\mathbf w}(t)-\mathcal{C}\mathbf b_m=\mathcal{C}(\mathbf w^*-\mathbf b_m)
	\ge \mathcal{C}(J^*-m)\mathbf b_1=\chi\,\mathcal{C}\mathbf b_1,
	\end{equation}
	which, for the spatial means at every $t\ge s$, reads
	\begin{equation}\label{eq:cons-lb}
		\bar W_1+\bar W_2\ge\chi u_0,\quad
		\sum_{j=3}^6\bar W_j\ge\chi v_0,\quad
		\bar W_1+\bar W_5+\bar W_6\ge\chi p_0,\quad
		\bar W_2+\bar W_3+\bar W_4\ge\chi q_0,
	\end{equation}
	where
	\[
	u_0=\tfrac1{a_1}+\tfrac1{a_2},\qquad
	p_0=\tfrac1{a_1}+\tfrac{1+c_4/a_2}{c_3}+\tfrac1{a_2},
	\]
	\[
	q_0=\tfrac1{a_1}+\tfrac1{a_2}+\tfrac{1+c_1/a_1}{c_2},\qquad
	v_0=\tfrac1{a_1}+\tfrac{1+c_1/a_1}{c_2}+\tfrac{1+c_4/a_2}{c_3}+\tfrac1{a_2}.
	\]
 These are the four conserved combinations: the first three correspond to the rows of $\mathcal{C}$,
and the fourth has coefficient vector $\mathbf r=(0,1,1,1,0,0)$.
Since $\mathbf r=(1,1,-1)\mathcal{C}$  and $\mathcal{C}\bar{\mathbf W}(t)=\mathcal{C}(\mathbf w^*-\mathbf b_m)$ given in~\eqref{eq:CW=cw-b}, the fourth combination
satisfies the identity
$$
\bar W_2+\bar W_3+\bar W_4=\mathbf r\bar{\mathbf W}=(1,1,-1)\mathcal{C} \bar{\mathbf W}=(1,1,-1)\mathcal{C}(\mathbf w^*-\mathbf b_m)
=\mathbf r(\mathbf w^*-\mathbf b_m).
$$
As $\mathbf w^*-\mathbf b_m\ge\chi\mathbf b_1$ and $\mathbf r\ge0$ componentwise, it follows that
$$
0\le \mathbf r\bigl(\mathbf w^*-\mathbf b_m-\chi\mathbf b_1\bigr)
=\bar W_2+\bar W_3+\bar W_4-\chi q_0 ,
$$
i.e.\ $\bar W_2+\bar W_3+\bar W_4\ge\chi q_0$, where $q_0=\mathbf r\mathbf b_1=b_{1,2}+b_{1,3}+b_{1,4}=\frac1{a_2}+\frac1{a_1}+\frac{1+c_1/a_1}{c_2}$.



\smallskip\noindent\textbf{Step 1 (one $\min$-reaction is active).} Set $c_0=\tfrac14\min\{u_0,v_0,p_0,q_0\}>0$. Then, at every time $t\ge s$, at least one of the two alternatives  holds: 
\begin{equation}\label{eq:active}
	\begin{gathered}\text{(I)}\ \ \bar W_1\ge c_0\chi\ \ \text{and}\ \ \bar W_3+\bar W_4\ge c_0\chi,\\
	\text{(II)}\ \ \bar W_2\ge c_0\chi\ \ \text{and}\ \ \bar W_5+\bar W_6\ge c_0\chi.\end{gathered}
\end{equation}
  Otherwise $\bar W_1<c_0\chi$ or $\bar W_3+\bar W_4<c_0\chi$, and $\bar W_2<c_0\chi$ or $\bar W_5+\bar W_6<c_0\chi$. In each of the four resulting cases one inequality in (\ref{eq:cons-lb}) is violated: the pairs $\{\bar W_1,\bar W_2\}$, $\{\bar W_3+\bar W_4,\bar W_5+\bar W_6\}$, $\{\bar W_1,\bar W_5+\bar W_6\}$ and $\{\bar W_2,\bar W_3+\bar W_4\}$ contradict, respectively, the first, second, third and fourth inequality.

\smallskip\noindent\textbf{Step 2 (cycle sweep).} We only treat case (II).  Case (I) is carried over to case (II) by the index permutation
\begin{equation}\label{eq:swap}
\sigma:\ (1,2,3,4,5,6)\ \longmapsto\ (2,1,6,5,4,3),
\end{equation}
which is an involution. On the components $\sigma$ acts as the interchange $u_1\leftrightarrow u_2$, $v_1\leftrightarrow v_4$, $v_2\leftrightarrow v_3$, accompanied by $a_1\leftrightarrow a_2$, $c_1\leftrightarrow c_4$, $c_2\leftrightarrow c_3$ and $D_1\leftrightarrow D_2$, $D_3\leftrightarrow D_6$, $D_4\leftrightarrow D_5$ (under which $\alpha$ and $\beta$ are exchanged as well). Under this relabelling the $j$-th equation of system~(\ref{eq:ChFA-Model-XY-PDEs}) is carried to the $\sigma(j)$-th one, that is, the first equation to the second, the third to the sixth and the fourth to the fifth, and conversely. The system is therefore merely permuted into itself, and case (I) becomes case (II). The diffusion coefficients have to be included, since the constants $\rho_i$, $K_j$ and $\vartheta$ below depend on the individual $D_k$. Thus the estimates obtained in case (II) are carried over verbatim by the same relabelling. 
From the translated system we have the lower-bound inequalities
\begin{equation}\label{eq:lb-ineq}
	\begin{aligned}
		(\partial_t-D_1\Delta+a_1)W_1&\ge a_2\min\{W_2,W_6\},\\
		(\partial_t-D_2\Delta+a_2)W_2&\ge a_1\min\{W_1,W_3\},\\
		(\partial_t-D_3\Delta+a_1+c_1)W_3&\ge c_2W_4,\\
		(\partial_t-D_4\Delta+c_2)W_4&\ge c_1W_3+a_2\min\{W_2,W_6\}\ge c_1W_3,\\
		(\partial_t-D_5\Delta+c_3)W_5&\ge c_4W_6+a_1\min\{W_1,W_3\}\ge c_4W_6,\\
		(\partial_t-D_6\Delta+a_2+c_4)W_6&\ge c_3W_5 .
	\end{aligned}
\end{equation}
We will use two elementary consequences of the semigroup representation and of Lemma~\ref{lem:kernel}. Fix $0<\epsilon<\tau$ (for instance $\epsilon=\tau/2$). All constants below depend only on the data (i.e., the reaction rates $a_i,c_j$, the diffusion coefficients $D_k$, and  domain $\Omega$) and on $\tau$.
\begin{itemize}
 
\item[(P1)] \emph{Persistence.} If $(\partial_t-D_i\Delta+\kappa_i)W_i\ge0$ and $W_i(\cdot, t_1)\ge c$, then by $H_i(t)1=1$,
\[
W_i(\cdot, t)\ge c e^{-\kappa_i(t-t_1)}\qquad(t\ge t_1).
\]
Throughout the four rounds below set $\rho_i=e^{-4\kappa_i\tau}$ and $\rho=\min_i\rho_i>0$, with $\kappa_i$ as in Lemma~\ref{lem:bounded}. Every lower bound already obtained persists up to $s+4\tau$ with factor at least $\rho$.
 
	\item[(P2)] \emph{(Response to a constant source.)} If $(\partial_t-D_A\Delta+\lambda_A)w_A\ge s_0\ge0$ on $[t_1,t_2]$ with $w_A(\cdot, t_1)\ge0$ and $t_2-t_1\le\tau$, then $w_A(\cdot,t_2)\ge\frac{s_0}{\lambda_A}\bigl(1-e^{-\lambda_A(t_2-t_1)}\bigr)$ (compare with the solution of $(\partial_t-D_A\Delta+\lambda_A)z=s_0$ started from $z(t_1)=0$).
\end{itemize}

 \emph{Round 1 ($t\in[s,s+\tau]$):} By Lemma~\ref{lem:mass} (uncapped) applied to the two linear chains, and by the heat-kernel lower bound for $W_2$, at $t=s+\tau$ we have
	\[
	W_3,\,W_4\ge k_1(\bar W_3+\bar W_4),\qquad W_5,\,W_6\ge k_1(\bar W_5+\bar W_6),\qquad W_2\ge k_1\bar W_2,
	\]
	where the means on the right are taken at time $s$ and $k_1>0$ depends only on the data and $\tau$. In case (II), $\bar W_2(s)\ge c_0\chi$ and $(\bar W_5+\bar W_6)(s)\ge c_0\chi$, hence
	\[
	W_2,\ W_5,\ W_6\ge k_1c_0\chi,\qquad t=s+\tau .
	\]
 
By (P1), these bounds persist throughout $[s+\tau,s+4\tau]$ with the factor $\rho$. In particular they hold on each subsequent response window. There are no gaps between windows.

	\emph{Round 2 ($t\in[s+\tau+\epsilon,s+2\tau]$):} On this window $a_2\min\{W_2,W_6\}\ge a_2\rho k_1c_0\chi=:K_1\chi$. By (P2), feeding $W_1$ and $W_4$ with the constant source $K_1\chi$,
	\[
	W_1\ge \frac{K_1\chi}{a_1}\bigl(1-e^{-a_1(\tau-\epsilon)}\bigr),\qquad
	W_4\ge \frac{K_1\chi}{c_2}\bigl(1-e^{-c_2(\tau-\epsilon)}\bigr),\qquad t=s+2\tau ,
	\]
	so that $W_1,W_4\ge K_2\chi$ at $t=s+2\tau$, where $K_2>0$ depends only on the data and $\tau$.
	
	\emph{Round 3 ($t\in[s+2\tau+\epsilon,s+3\tau]$):} Persisting the previous bounds by (P1), $W_1,W_4\ge \rho K_2\chi$ on this window. Feeding $W_3$ by $W_4$ through (P2) gives $W_3\ge K_3\chi$ at $t=s+3\tau$; since also $W_1\ge\rho K_2\chi$ at that time, pointwise,
	\[
	a_1\min\{W_1,W_3\}\ge K_4\chi,\qquad t=s+3\tau ,
	\]
	for data-dependent constants $K_3,K_4>0$.
	
	\emph{Round 4 ($t\in[s+3\tau+\epsilon,s+4\tau]$):} Persisting $W_1,W_3$ by (P1) on this window, the source of $W_2$ and $W_5$ satisfies
	\[
	a_1\min\{W_1,W_3\}\ge \rho K_4\chi ,
	\]
	the factor $\rho$ coming from the persistence. Feeding $W_2$ and $W_5$ with this constant source through (P2) gives
	\[
	W_2\ge K_5\chi,\qquad W_5\ge K_5\chi,\qquad t=s+4\tau ,
	\]
	for a data-dependent $K_5>0$. This closes the cycle: the bounds on $W_1$, $W_3$, $W_4$ and $W_6$ obtained above cover the remaining components, so all six of them are now bounded below.

\smallskip\noindent\textbf{Step 3 (reassemble the floor).} Persisting all the bounds above up to $t=s+4\tau$ by (P1) , there is a constant $K_6>0$, depending only on the data and $\tau$, such that $W_i\ge K_6\chi$ for every $i=1,\cdots,6$ at $t=s+4\tau$. Multiplying by the positive weights $a_1,a_1,a_2,a_2,\alpha,\beta$ appearing in (\ref{eq:def-F}), we obtain a data-dependent 
$K>0$ with
\[
a_1W_1,\ a_1W_3,\ a_2W_2,\ a_2W_6,\ \alpha W_4,\ \beta W_5\ \ge\ K\chi,\qquad t=s+4\tau .
\] 
Translated back, each of the six quantities in (\ref{eq:def-F}) exceeds $m+K\chi$ at every point, so $m(s+4\tau)\ge m+K\chi=m+K(J^*-m)$. Hence
\[
\chi(s+4\tau)=J^*-m(s+4\tau)\le (1-K)\,\chi(s).
\]
For each of cases (I) and (II) the argument gives a positive constant. Replace $K$ by the smaller of these two constants. Then $\vartheta=\min\{K,1/2\}\in(0,1)$ yields (\ref{eq:contraction}).


 It remains to iterate the fixed-time contraction to reach the exponential convergence of the floor.  If $\chi(0)=0$, then $m(0)=J^*$ and hence, $m$ being non-decreasing and bounded above by $J^*$, $m\equiv J^*$.  Assume therefore $\chi(0)>0$. At each step either $\chi(4k\tau)>0$, and Proposition~\ref{prop:contraction} applies, or $\chi(4k\tau)=0$, in which case the same monotonicity gives $m\equiv J^*$ from that time on and the conclusion is already reached. Iterating Proposition~\ref{prop:contraction} along $s=0,4\tau,8\tau,\cdots$ (which is legitimate since $m(t)\le J^*$ throughout---by Lemma~\ref{lem:cons-upper} applied to the spatial mean $\bar{\mathbf w}(t)$: since $\bar{\mathbf w}(t)\ge\mathbf b_{m(t)}$, we have $F(\bar{\mathbf w}(t))\le J^*$, while $m(t)\le F(\bar{\mathbf w}(t))$ by the concavity of $F$ noted after \eqref{eq:def-F} --- and since Lemma~\ref{lem:floor-increasing} keeps $m$ non-decreasing) gives
\[
\chi(4k\tau)\le (1-\vartheta)^k\chi(0)\to 0, \quad \text{as}\; k\to\infty.
\]
Hence the floor converges to $J^*$ exponentially: as $t\to \infty$,
\begin{equation}\label{eq:floor-conv}
m(t)\to J^*, \qquad J^*-m(t)\le C e^{-\sigma t},\quad \sigma>0 .
\end{equation}

\end{proof}

\subsection{Componentwise convergence}

The following lemma generalizes Lemma~4.3 in~\cite{Ding2024-JMAA}, and will be used in the proof of solution convergence. 
\begin{lemma}[Diagonal diffusion and exponential rate]\label{lem:diag-decay}
Let $A$ be a real $N\times N$ Metzler matrix ($A_{ij}\ge0$ for $i\ne j$) with $\mathbf 1^{\mathsf T}A=\mathbf 0$ and such that zero is a one-fold eigenvalue of $A$, all the remaining eigenvalues having strictly negative real parts (this holds automatically when $A$ is irreducible). Let $D=\operatorname{diag}(d_1,\cdots,d_N)$ with $d_i>0$,  and let $U\in C^{2,1}(\bar\Omega\times(0,\infty);\mathbb R^{N})\cap C(\bar\Omega\times[0,\infty))$ be a classical solution of
\[
\partial_t U-D\Delta U=AU+\delta(x,t)\ \ \text{in }\Omega\times(0,\infty),\qquad \partial_\eta U=0\ \ \text{on }\partial\Omega\times(0,\infty),
\]
where
\begin{equation}\label{eq:mass-hyp}
\|\delta(\cdot,t)\|_{L^\infty(\Omega)}\to0\quad\text{and}\quad M(t):=\frac1{|\Omega|}\int_\Omega\mathbf 1^{\mathsf T}U(\cdot,t)\,\mathrm dx\to M_\infty\in\mathbb R\quad(t\to\infty).
\end{equation}
Then $U(\cdot,t)$ converges uniformly on $\bar\Omega$ to the constant vector $U^{\infty}\in\ker A$ singled out by
\[
\mathbf 1^{\mathsf T}U^{\infty}=M_\infty .
\]

If moreover $\|\delta(\cdot,t)\|_{L^\infty(\Omega)}\le C_\delta e^{-\nu t}$ and $|M(t)-M_\infty|\le C_Me^{-\nu t}$ for some $\nu>0$, the convergence is exponential: denoting by $\lambda_1>0$ the first non-zero Neumann eigenvalue of $-\Delta$ on $\Omega$ and setting
\[
\begin{aligned}
\mu&:=\lambda_1\min_id_i,\qquad \kappa_0:=\min\bigl\{-\operatorname{Re}\lambda:\ \lambda\in\operatorname{spec}(A),\ \lambda\ne0\bigr\}>0,\\
\gamma^{*}&:=\min\{\mu,\kappa_0,\nu\},
\end{aligned}
\]
with the convention $\kappa_0:=+\infty$ when $\operatorname{spec}(A)=\{0\}$ (the case $N=1$, $A=0$ of a scalar heat equation with a source), so that $\gamma^{*}=\min\{\mu,\nu\}$ there. Then, for every $0<\gamma<\gamma^{*}$, there are constants $C_\gamma,C'_\gamma>0$, depending on $A,D,\Omega,N,\gamma,\nu$ and on $\|U(\cdot,0)\|_{L^2(\Omega)}$, $C_\delta$ and $C_M$, such~that

\[
\|U(\cdot,t)-U^{\infty}\|_{L^2(\Omega)}\le C_\gamma e^{-\gamma t}\quad (t\ge0),\qquad
\|U(\cdot,t)-U^{\infty}\|_{L^\infty(\Omega)}\le C'_\gamma e^{-\gamma t}\quad (t\ge1).
\]

\end{lemma}
%

\begin{proof}
The proof is given in~\ref{app:proof-diag-decay}.
\end{proof}


Let $\mathbf w$ be the solution of system~\eqref{eq:ChFA-Model-XY-PDEs}--\eqref{eq:PDEs-Initial}, so that the conservation laws \eqref{eq:cons-matrix} hold, and let $m$ be the floor~\eqref{eq:def-mt}. By Proposition~\ref{prop:contraction}, $m(t)\to J^{*}$ as $t\to\infty$.
Relying on this, we will prove Theorem~\ref{thm:main-convergence}, i.e., 
 $\mathbf w(\cdot,t)\to\mathbf w^{*}$ uniformly in $x$ as $t\to\infty$.
\begin{proof}[Proof of Theorem~\ref{thm:main-convergence}]
Uniform boundedness first gives uniform parabolic H\"older estimates on time windows separated from zero. Since $\mathbf R$ is Lipschitz, the forcing inherits these estimates. Boundary Schauder estimates then give relative compactness of $\{\mathbf w(\cdot, t):t\ge1\}$ in $C(\bar\Omega;\mathbb R^6)$. It therefore suffices to identify each limit point $\hat{\mathbf w}(\cdot)=\lim_k\mathbf w(\cdot, t_k)$, $t_k\to\infty$.

\emph{The frozen indices.} Write $S_1=\{1,2\}$, $S_2=\{1,5,6\}$, $S_3=\{2,3,4\}$ and $S_4=\{3,4,5,6\}$ for the supports of the four conserved sums. Let $I$ be the set of alternatives in Lemma~\ref{lem:cons-upper} that hold at $\mathbf w^*$. Then
\[
\mathcal F:=\{i:w_i^*=b_{J^*,i}\}=\bigcup_{k\in I}S_k.
\]
Indeed, the equilibrium equations imply that $v_2^*=b_{J^*,4}$ if and only if $v_1^*=b_{J^*,3}$, and similarly for $v_3^*,v_4^*$. This accounts for all ties. Passing to a limit point in $\mathbf w\ge\mathbf b_{m(t)}$ and in the integral conservation laws gives
		\begin{equation}\label{eq:limit-point}
		\hat{\mathbf w}\ge\mathbf b_{J^{*}},\qquad \int_\Omega \mathcal{C}\hat{\mathbf w}\,\mathrm dx=\mathcal{C}\mathbf w^{*}|\Omega| .
		\end{equation}
		For any alternative $k$ that occurs, $\varphi_k(\hat{\mathbf w})\ge\varphi_k(\mathbf w^{*})$ pointwise while the two integrals agree, and every summand of $\varphi_k$ dominates the corresponding component of $\mathbf b_{J^{*}}$. Hence $\hat w_i\equiv w_i^{*}$ for all $i\in\mathcal F$. As $\mathcal F$ depends on $\mathbf w^{*}$ only, relative compactness then gives
		\begin{equation}\label{eq:frozen}
		\sup_{x\in\Omega}|w_i(x,t)-w_i^{*}|\to0\qquad(t\to\infty,\ i\in\mathcal F).
		\end{equation}

		\emph{The fluxes.} The bound $\mathbf w\ge\mathbf b_{m(t)}$, together with $b_{m,1}=b_{m,3}=m/a_1$ and $b_{m,2}=b_{m,6}=m/a_2$, gives $a_1\min\{u_1,v_1\},\,a_2\min\{u_2,v_4\}\ge m(t)\to J^{*}$. Conversely, in each alternative one argument of each minimum belongs to $\mathcal F$ and equals $J^{*}/a_1$, respectively $J^{*}/a_2$, at equilibrium, so by (\ref{eq:frozen}) that minimum is at most $J^{*}/a_i+o(1)$. With $\rho_1=a_1\min\{u_1,v_1\}-J^{*}$ and $\rho_2=a_2\min\{u_2,v_4\}-J^{*}$,
		\begin{equation}\label{eq:flux-conv}
		\|\rho_1(\cdot,t)\|_{L^\infty(\Omega)}+\|\rho_2(\cdot,t)\|_{L^\infty(\Omega)}\to0\qquad(t\to\infty).
		\end{equation}

		\emph{The deviation system.} Since $\mathbf R(\mathbf w^{*})=\mathbf 0$, the two minima enter the equations for $z=\mathbf w-\mathbf w^{*}$ only through $\rho_1,\rho_2$, and the system reads exactly
		\begin{equation}\label{eq:dev-system}
		\begin{aligned}
		&\partial_tz-\mathbf D\Delta z=Bz+\delta_z,\qquad B=\operatorname{diag}(0,0,A_v,A_w),\\
		&\delta_z=(-\rho_1+\rho_2,\ \rho_1-\rho_2,\ -\rho_1,\ \rho_2,\ \rho_1,\ -\rho_2)^{\mathsf T},
		\end{aligned}
		\end{equation}
		with $A_v=\bigl(\begin{smallmatrix}-c_1&c_2\\ c_1&-c_2\end{smallmatrix}\bigr)$, $A_w=\bigl(\begin{smallmatrix}-c_3&c_4\\ c_3&-c_4\end{smallmatrix}\bigr)$ and $\|\delta_z(\cdot,t)\|_{L^\infty(\Omega)}\to0$. No branch of either minimum is selected here, so (\ref{eq:dev-system}) covers the degenerate case as well.

		\emph{The remaining coordinates.} By (\ref{eq:dev-system}) each of the four groups $\{u_1\}$, $\{u_2\}$, $G_v=\{v_1,v_2\}$, $G_w=\{v_3,v_4\}$ obeys $\partial_tz_G-D_G\Delta z_G=A_Gz_G+(\delta_z)_G$, where $A_G$ is Metzler with $\mathbf 1^{\mathsf T}A_G=\mathbf 0$ and a simple eigenvalue $0$ ($\ker A_v=\operatorname{span}(c_2,c_1)^{\mathsf T}$, $\ker A_w=\operatorname{span}(c_4,c_3)^{\mathsf T}$, $\ker A_G=\mathbb R$ if $A_G=0$), and $\|(\delta_z)_G\|_{L^\infty}\to0$. For every group $G\not\subset\mathcal F$ (a group is identified with the set of its indices, so that $G,\mathcal F\subset\{1,\cdots,6\}$) some $\varphi_k$ has $\operatorname{supp}\varphi_k\subset G\cup\mathcal F$. It expresses the mean $\bar z_G:=\frac1{|\Omega|}\int_\Omega\mathbf 1^{\mathsf T}z_G$ through means of frozen coordinates only, namely
		\[
		\text{(i)}\ \ \bar z_{G_v}=-\bar z_{u_2},\ \ \bar z_{G_w}=-\bar z_{u_1};\qquad
		\text{(ii)}\ \ \bar z_{G_v}=-(\bar z_{v_3}+\bar z_{v_4}),\ \ \bar z_{u_2}=-\bar z_{u_1};
		\]
		\[
		\text{(iii)}\ \ \bar z_{G_w}=-(\bar z_{v_1}+\bar z_{v_2}),\ \ \bar z_{u_1}=-\bar z_{u_2};\qquad
		\text{(iv)}\ \ \bar z_{u_1}=-(\bar z_{v_3}+\bar z_{v_4}),\ \ \bar z_{u_2}=-(\bar z_{v_1}+\bar z_{v_2}),
		\]
		so that $\bar z_G\to0$ by (\ref{eq:frozen}). Lemma~\ref{lem:diag-decay} then yields $z_G\to U_G^{\infty}$ uniformly, with $U_G^{\infty}\in\ker A_G$ and $\mathbf 1^{\mathsf T}U_G^{\infty}=0$, hence $U_G^{\infty}=0$; for $G\subset\mathcal F$ the same conclusion is (\ref{eq:frozen}). Thus $\hat{\mathbf w}=\mathbf w^{*}$ for every limit point, and relative compactness gives $\mathbf w(\cdot,t)\to\mathbf w^{*}$ uniformly on $\bar\Omega$.

\end{proof}

 \section{Proof of Theorem~\ref{thm:main-convergence-exp}}

Theorem~\ref{thm:main-convergence-exp} asserts that the solution  $\mathbf w(x,t)$ of  system~(\ref{eq:ChFA-Model-XY-PDEs})--(\ref{eq:PDEs-Initial}) converges to
the constant equilibrium $\mathbf w^*$ at an exponential rate.  We prove this below by distinguishing two cases, according as $\mathbf w^*$ is non-degenerate or degenerate.

 \subsection{Non-degenerate case: $u_1^*\neq v_1^*$ and $u_2^*\neq v_4^*$.  }
%

Suppose that the constant equilibrium $\mathbf w^*$ satisfies $u_1^*\neq v_1^*$ and $u_2^*\neq v_4^*$.  We will prove~\eqref{eq:thm2-formula}, i.e.,
$
 	\|\mathbf w(\cdot,t)-\mathbf w^{*}\|_{L^{\infty}(\Omega)}\le C\,\|\mathbf w(\cdot,0)-\mathbf w^{*}\|_{L^{\infty}(\Omega)}\,e^{-\gamma t}.
$
for $t\geq 0$.

	Denote
	\[
	z:=\mathbf w-\mathbf w^{*},\qquad \rho_0:=\tfrac14\min\bigl\{|u_1^{*}-v_1^{*}|,\ |u_2^{*}-v_4^{*}|\bigr\}>0 .
	\]
	Since $\mathbf w(\cdot,t)\rightrightarrows\mathbf w^{*}$ by Theorem~\ref{thm:main-convergence}, there exists a time $T>0$ such that  
	$\|z(\cdot,t)\|_{L^{\infty}}\le\rho_0$  for any $t\geq T$.  
		For $t\ge T$, $|z_1-z_3|\le2\rho_0<|u_1^*-v_1^*|$ and $|z_2-z_6|\le2\rho_0<|u_2^*-v_4^*|$. Thus both minima have fixed branches throughout $\bar\Omega$, and the deviation equation is exactly linear. For each coordinate ordering listed below, let $P$ be its permutation matrix and set
		\[
		\widetilde z=Pz,\qquad \widetilde D=P\mathbf DP^{-1}.
		\]
		The equation in the reordered coordinates is
		\begin{equation}\label{eq:dev-linear-Ahat-0}
			\partial_t\widetilde z-\widetilde D\Delta\widetilde z=\hat A\widetilde z.
		\end{equation}
		The diffusion diagonals in cases (i)--(iv) are, respectively,
		\[
		\begin{aligned}
			&(D_1,D_2,D_3,D_4,D_5,D_6),\\
			&(D_1,D_5,D_6,D_2,D_3,D_4),\\
			&(D_2,D_3,D_4,D_1,D_5,D_6),\\
			&(D_3,D_4,D_5,D_6,D_1,D_2).
		\end{aligned}
		\]
		The corresponding reaction matrices $\hat A$ are as follows.  
	\begin{itemize}
		\item[(i)] $u_1^*<v_1^*$ and $u_2^*<v_4^*$, with the coordinates ordered as $(u_1,u_2\,|\,v_1,v_2\,|\,v_3,v_4)$:
		\[
		\hat A=\left[\begin{array}{cc|cc|cc}
			-a_1 & a_2 & 0 & 0 & 0 & 0\\
			a_1 & -a_2 & 0 & 0 & 0 & 0\\\hline
			-a_1 & 0 & -c_1 & c_2 & 0 & 0\\
			0 & a_2 & c_1 & -c_2 & 0 & 0\\\hline
			a_1 & 0 & 0 & 0 & -c_3 & c_4\\
			0 & -a_2 & 0 & 0 & c_3 & -c_4
		\end{array}\right].
		\]
		\item[(ii)] $u_1^*<v_1^*$ and $u_2^*>v_4^*$, with the coordinates ordered as $(u_1,v_3,v_4\,|\,u_2\,|\,v_1,v_2)$:
		\[
		\hat A=\left[\begin{array}{ccc|c|cc}
			-a_1 & 0 & a_2 & 0 & 0 & 0\\
			a_1 & -c_3 & c_4 & 0 & 0 & 0\\
			0 & c_3 & -(a_2+c_4) & 0 & 0 & 0\\\hline
			a_1 & 0 & -a_2 & 0 & 0 & 0\\\hline
			-a_1 & 0 & 0 & 0 & -c_1 & c_2\\
			0 & 0 & a_2 & 0 & c_1 & -c_2
		\end{array}\right].
		\]
		\item[(iii)] $u_1^*>v_1^*$ and $u_2^*<v_4^*$, with the coordinates ordered as $(u_2,v_1,v_2\,|\,u_1\,|\,v_3,v_4)$:
		\[
		\hat A=\left[\begin{array}{ccc|c|cc}
			-a_2 & a_1 & 0 & 0 & 0 & 0\\
			0 & -(a_1+c_1) & c_2 & 0 & 0 & 0\\
			a_2 & c_1 & -c_2 & 0 & 0 & 0\\\hline
			a_2 & -a_1 & 0 & 0 & 0 & 0\\\hline
			0 & a_1 & 0 & 0 & -c_3 & c_4\\
			-a_2 & 0 & 0 & 0 & c_3 & -c_4
		\end{array}\right].
		\]
		\item[(iv)] $u_1^*>v_1^*$ and $u_2^*>v_4^*$, with the coordinates ordered as $(v_1,v_2,v_3,v_4\,|\,u_1\,|\,u_2)$:
		\[
		\hat A=\left[\begin{array}{cccc|c|c}
			-(a_1+c_1) & c_2 & 0 & 0 & 0 & 0\\
			c_1 & -c_2 & 0 & a_2 & 0 & 0\\
			a_1 & 0 & -c_3 & c_4 & 0 & 0\\
			0 & 0 & c_3 & -(a_2+c_4) & 0 & 0\\\hline
			-a_1 & 0 & 0 & a_2 & 0 & 0\\\hline
			a_1 & 0 & 0 & -a_2 & 0 & 0
		\end{array}\right].
		\]
	\end{itemize}	
		We apply Lemma~\ref{lem:diag-decay} block by block in each of the four cases. Write $\bar z_i=|\Omega|^{-1}\int_\Omega z_i\,dx$. Integral conservation gives
		\begin{equation}\label{eq:v6gpt-mass-identities}
			\begin{aligned}
				\bar z_1+\bar z_2&=0,\\
				\bar z_1+\bar z_5+\bar z_6&=0,\\
				\bar z_2+\bar z_3+\bar z_4&=0,\\
				\bar z_3+\bar z_4+\bar z_5+\bar z_6&=0.
			\end{aligned}
		\end{equation}
		In each displayed matrix the first diagonal block is autonomous, Metzler, irreducible, and has zero column sums. Its dimension is $2$, $3$, $3$ or $4$, respectively. Its zero eigenvalue is simple and all other eigenvalues have strictly negative real parts. The remaining diagonal blocks are either the two-state conservative matrices
		\[
		\begin{pmatrix}-c_1&c_2\\c_1&-c_2\end{pmatrix},\qquad
		\begin{pmatrix}-c_3&c_4\\c_3&-c_4\end{pmatrix},
		\]
		or scalar zero blocks, and hence also satisfy the hypotheses of Lemma~\ref{lem:diag-decay}.
		
		Let $A_G$ denote a diagonal block and let $D_G$ contain the corresponding, consistently permuted diffusion coefficients. Put
		\[
		\omega:=\min_G\left\{\lambda_1\min_{i\in G}D_i,\ \kappa_0(A_G)\right\}>0,
		\]
		where $\kappa_0(A_G)$ is the gap of its nonzero spectrum and is $+\infty$ for a scalar zero block. The blocks $A_G$, and with them the value of $\omega$, are not the same in the four cases: the signs of $u_1^{*}-v_1^{*}$ and of $u_2^{*}-v_4^{*}$ select the case, and these signs are fixed by the conserved masses. Let $\omega_{(i)},\cdots,\omega_{(iv)}$ be the four corresponding values of the quantity just defined; each of them is positive and depends on $a_i$, $c_j$, $\mathbf D$ and $\Omega$ only. Setting $\omega_{*}:=\min\{\omega_{(i)},\cdots,\omega_{(iv)}\}>0$ and choosing $0<\gamma_3<\gamma_2<\gamma_1<\omega_{*}$ once and for all therefore produces, in whichever case occurs, rates that are still smaller than the corresponding $\omega$, while $\gamma_1,\gamma_2,\gamma_3$ themselves are now independent of the case, hence of the initial data. 
		
		 \emph{The rate $\nu$ of the lower layers.} In each of the four cases the forcing of a lower block is a linear combination of the components of the blocks already treated, and its mass defect $M(t)$ is a linear combination of their means. If a component obeys $\|z_i(\cdot,t)\|_{L^{\infty}(\Omega)}\le C_1e^{-\gamma_1t}$, then so does its mean, since $|\bar z_i(t)|\le\|z_i(\cdot,t)\|_{L^{\infty}(\Omega)}$. Consequently both $\|\delta(\cdot,t)\|_{L^{\infty}(\Omega)}$ and $|M(t)-M_\infty|$ are $O(e^{-\gamma_1t})$, and Lemma~\ref{lem:diag-decay} applies to the next layer with $\nu=\gamma_1$; there $\gamma^{*}=\min\{\mu,\kappa_0,\gamma_1\}>\gamma_2$, so that the choice of $\gamma_2$ made above is admissible.  After the time shift $t\mapsto T+t$ used in the lemma, the forcing decay $O(e^{-\gamma_1 s})$ is inherited for $s\ge1$ from the block already treated. On the compact layer $0\le s<1$ the forcing is merely bounded (by the comparison bound of Lemma~\ref{lem:bounded}), and since $e^{-\gamma_1 s}\ge e^{-\gamma_1}$ there, enlarging $C_\delta$ absorbs this layer. 
		
		\emph{Case (i).} The first block $(z_1,z_2)$ has zero mean sum by~\eqref{eq:v6gpt-mass-identities}. Lemma~\ref{lem:diag-decay}, applied after the time shift $t\mapsto T+t$, gives exponential convergence of both components to zero at rate $\gamma_1$. The two remaining blocks $(z_3,z_4)$ and $(z_5,z_6)$ have forcing vectors $(-a_1z_1,a_2z_2)$ and $(a_1z_1,-a_2z_2)$. Their mean sums are $-\bar z_2$ and $-\bar z_1$, respectively. Thus both their forcings and their mass defects decay exponentially at rate $\gamma_1$. The same lemma gives convergence of each block to zero at rate $\gamma_2$.
		
		\emph{Case (ii).} The autonomous block $(z_1,z_5,z_6)$ has zero mean sum and therefore decays at rate $\gamma_1$. The scalar $z_2$ is forced by $a_1z_1-a_2z_6$ and has mean $-\bar z_1$. The block $(z_3,z_4)$ is forced by $(-a_1z_1,a_2z_6)$ and has mean sum $-(\bar z_5+\bar z_6)$. The scalar version and the two-state version of the lemma give zero limits and exponential decay at rate $\gamma_2$.
		
		\emph{Case (iii).} The autonomous block $(z_2,z_3,z_4)$ has zero mean sum and decays at rate $\gamma_1$. The scalar $z_1$ is forced by $a_2z_2-a_1z_3$ and has mean $-\bar z_2$. The block $(z_5,z_6)$ is forced by $(a_1z_3,-a_2z_2)$ and has mean sum $-(\bar z_3+\bar z_4)$. Both again decay to zero at rate $\gamma_2$.
		
		\emph{Case (iv).} The autonomous block $(z_3,z_4,z_5,z_6)$ has zero mean sum and decays at rate $\gamma_1$. The scalar components $z_1,z_2$ have forcing terms $-a_1z_3+a_2z_6$ and $a_1z_3-a_2z_6$, and their means are $-(\bar z_5+\bar z_6)$ and $-(\bar z_3+\bar z_4)$. The scalar version of the lemma gives decay to zero at rate $\gamma_2$.
		
		The strict decrease of rates absorbs any polynomial factors arising from resonant convolutions. In all cases, at the fixed positive rate $\gamma=\gamma_3$, these estimates yield a finite trajectory-dependent constant $C_T$ such that
		\[
		\|z(t)\|_\infty\le C_Te^{-\gamma(t-T)},\qquad t\ge T+1.
		\]
		The restriction $t\ge T+1$ only serves to accommodate the positive waiting time in the $L^\infty$ part of Lemma~\ref{lem:diag-decay}. On the remaining compact interval the solution is bounded and continuous. Consequently the finite constant
		\[
		 C:=\max\left\{1,\ \frac{C_Te^{\gamma T}}{\|z(0)\|_\infty},\
		\sup_{0\le t\le T+1}e^{\gamma t}\,\frac{\|z(t)\|_\infty}{\|z(0)\|_\infty}\right\} 
		\]
		 gives $\|z(t)\|_\infty\le C\,\|z(0)\|_\infty\,e^{-\gamma t}$ for every $t\ge0$ (if $z(\cdot,0)\equiv\mathbf 0$ then $z\equiv\mathbf 0$ and the estimate is trivial).  This proves the assertion with the stated dependence of the constants.

\subsection{Degenerate case: $u_1^{*}=v_1^{*}$ or $u_2^{*}=v_4^{*}$ }


This subsection proves \eqref{eq:thm2-formula} for a degenerate constant equilibrium, i.e., $u_1^{*}=v_1^{*}$ or $u_2^{*}=v_4^{*}$. By the permutation $\sigma$ of \eqref{eq:swap}, which exchanges $u_1$ with $u_2$, $v_1$ with $v_4$, $v_2$ with $v_3$ and, correspondingly, $a_1$ with $a_2$, $c_1$ with $c_4$, $c_2$ with $c_3$, we may assume $u_1^{*}=v_1^{*}$; the case $u_2^{*}=v_4^{*}$, $u_1^{*}\neq v_1^{*}$ follows by relabelling. The proof combines the exponential decay of the floor gap, already established in \eqref{eq:floor-conv}, with the conservation laws and a pointwise spike estimate. In particular it does not require selecting a branch of either minimum at positive times.

\begin{lemma}
	\label{lem:spike}
Let $\alpha_0\in(0,1)$ and $K>0$. There is a constant $C_S$, depending only on $\alpha_0$, $K$ and $\Omega$, such that for every $\varepsilon\in(0,1]$ the following holds: if $y\in C^{\alpha_0}(\bar\Omega)$ has H\"older seminorm $[y]_{C^{\alpha_0}(\bar\Omega)}\le K$ and satisfies $y\ge-\varepsilon$ in $\Omega$ and $\int_\Omega y\,\mathrm dx\le\varepsilon|\Omega|$, then
\[
y(x)\le C_S\,\varepsilon^{\alpha_0/(n+\alpha_0)}\qquad(x\in\Omega).
\]
\end{lemma}

\begin{proof}
Since $\Omega$ is bounded with smooth boundary, there are $c_0,r_0>0$ such that $|B(x_0,r)\cap\Omega|\ge c_0r^{n}$ for every $x_0\in\bar\Omega$ and every $0<r\le r_0$. Suppose $y(x_0)=\zeta>0$ for some $x_0\in\bar\Omega$ and put $\rho:=\min\{(\zeta/2K)^{1/\alpha_0},r_0\}$. Then $y\ge\zeta-K|x-x_0|^{\alpha_0}\ge\zeta/2$ on $B(x_0,\rho)\cap\Omega$, and therefore
\[
\varepsilon|\Omega|\ge\int_\Omega y\,\mathrm dx\ge \frac{\zeta}{2}\,c_0\rho^{n}-\varepsilon|\Omega|,
\qquad\text{i.e.,}\qquad \zeta\,\rho^{n}\le \frac{4|\Omega|}{c_0}\,\varepsilon .
\]
If $\rho=(\zeta/2K)^{1/\alpha_0}$, this reads $\zeta^{1+n/\alpha_0}\le \bigl(4|\Omega|/c_0\bigr)(2K)^{n/\alpha_0}\varepsilon$; if $\rho=r_0$, it reads $\zeta\le 4|\Omega|\varepsilon/(c_0r_0^{n})$. Since $0<\varepsilon\le1$ and $0<\alpha_0/(n+\alpha_0)<1$, in either case $\zeta\le C_S\varepsilon^{\alpha_0/(n+\alpha_0)}$ with a constant $C_S$ of the stated dependence.
\end{proof}

\smallskip
\emph{H\"older bounds for the deviation.} Let $z:=\mathbf w-\mathbf w^{*}$. Each component $z_i$ solves $\partial_tz_i-D_i\Delta z_i=R_i(\mathbf w)$ in $\Omega\times(0,\infty)$ with homogeneous Neumann boundary conditions, and $|R_i(\mathbf w)|$ is bounded, on $\Omega\times(1,\infty)$, by a constant depending only on the data and on $\mathbf w^{*}$: the comparison argument in the proof of Lemma~\ref{lem:bounded} gives $\|\mathbf w(\cdot,t)\|_{L^{\infty}(\Omega)}\le C\,(M_0+N_0)|\Omega|$ for $t\ge1$, uniformly over initial data in the mass class of $\mathbf w^{*}$. Parabolic $W^{2,1}_p$ estimates on the cylinders $\Omega\times(t-1,t+1)$, $t\ge2$, which are contained in $\Omega\times(1,\infty)$ and therefore inherit the preceding bound, with $p$ large, and Morrey's inequality therefore provide an exponent $\alpha_0\in(0,1)$ and a constant $K_H>0$, both depending only on $a_i$, $c_j$, $\mathbf D$, $\Omega$ and on $\mathbf w^{*}$, such that
\begin{equation}\label{eq:deg-holder}
[z_i(\cdot,t)]_{C^{\alpha_0}(\bar\Omega)}\le K_H\qquad(t\ge2,\ i=1,\cdots,6).
\end{equation}

\smallskip
\emph{One-sided decay from the floor.} Fixing $\tau=1$ in Proposition~\ref{prop:contraction}, the iteration \eqref{eq:floor-conv} gives constants $\sigma>0$ and $C_F>0$, depending only on the data and on $\mathbf w^{*}$, such that
\begin{equation}\label{eq:deg-floor}
0\le J^{*}-m(t)\le C_Fe^{-\sigma t}\qquad(t\ge0).
\end{equation}
Since $\mathbf w(\cdot,t)\ge\mathbf b_{m(t)}$ by \eqref{eq:box}, and $\mathbf w^{*}\ge\mathbf b_{J^{*}}$ by \eqref{eq:Fw=J}, every index $i$ with $w_i^{*}=b_{J^{*},i}$ satisfies
\begin{equation}\label{eq:deg-lower}
z_i(x,t)\ge b_{m(t),i}-w_i^{*}=-\bigl(J^{*}-m(t)\bigr)b_{1,i}\ge -C_Fb_{1,i}e^{-\sigma t}\qquad(x\in\Omega,\ t\ge0).
\end{equation}
Under the standing assumption $u_1^{*}=v_1^{*}$ we have $u_1^{*}=v_1^{*}=J^{*}/a_1$, and the equilibrium relation $R_4(\mathbf w^{*})=0$ gives $c_2v_2^{*}=c_1v_1^{*}+J^{*}$, i.e., $v_2^{*}=J^{*}/\alpha$. Moreover $J^{*}=a_2\min\{u_2^{*},v_4^{*}\}$. The frozen set $\mathcal F:=\{i:w_i^{*}=b_{J^{*},i}\}$ therefore always contains $\{1,3,4\}$, and one of the following alternatives occurs:
\begin{itemize}
\item[(A)] $u_2^{*}\le v_4^{*}$. Then $u_2^{*}=J^{*}/a_2$, so $\mathcal F\supset\{1,2,3,4\}$, while $v_4^{*}=J^{*}/a_2+(v_4^{*}-u_2^{*})$ and, from $R_5(\mathbf w^{*})=0$, $v_3^{*}=J^{*}/\beta+\frac{c_4}{c_3}(v_4^{*}-u_2^{*})$.
\item[(B)] $u_2^{*}>v_4^{*}$. Then $J^{*}=a_2v_4^{*}$, so $v_4^{*}=J^{*}/a_2$ and, from $R_5(\mathbf w^{*})=0$, $v_3^{*}=J^{*}/\beta$. Hence $\mathcal F\supset\{1,3,4,5,6\}$, while $u_2^{*}=J^{*}/a_2+(u_2^{*}-v_4^{*})$.
\end{itemize}

\smallskip
\emph{Two-sided decay of the frozen components.} Let $i\in\mathcal F$. The integral of $z_i$ is two-sided $O(e^{-\sigma t})$.  In case (A) we use the conserved sums $\varphi_1=u_1+u_2$ and $\varphi_3=u_2+v_1+v_2$ of the proof of Lemma~\ref{lem:cons-upper}, all of whose summands are frozen, so that, with $b_{\max}:=\max_jb_{1,j}$,
\begin{align*}
\int_\Omega z_1\,\mathrm dx&=-\int_\Omega z_2\,\mathrm dx\le C_Fb_{1,2}|\Omega|e^{-\sigma t},\\
\int_\Omega z_3\,\mathrm dx&=-\int_\Omega(z_2+z_4)\,\mathrm dx\le 2C_Fb_{\max}|\Omega|e^{-\sigma t},
\end{align*}
and similarly for $\int_\Omega z_2$ and $\int_\Omega z_4$.  Whenever $\mathcal F\supseteq\{1,3,4,5,6\}$, which holds in case (B) and in case (A) with equality $u_2^{*}=v_4^{*}$, where $\mathcal F=\{1,\cdots,6\}$, we use $\varphi_2=u_1+v_3+v_4$ and $\varphi_4=v_1+v_2+v_3+v_4$, whose summands are frozen as well, e.g.\ $\int_\Omega z_1=-\int_\Omega(z_5+z_6)$ and $\int_\Omega z_3=-\int_\Omega(z_4+z_5+z_6)$. The matching lower bounds are \eqref{eq:deg-lower}. Lemma~\ref{lem:spike}, applied to $z_i(\cdot,t)$, $t\ge2$, with $\varepsilon=Ce^{-\sigma t}$, where $C$ is supplied by \eqref{eq:deg-lower} and the mean bounds above  (if this $\varepsilon$ exceeds $1$, then $Ce^{-\nu_S t}\ge Ce^{-\sigma t}>1$ while $\|z_i(\cdot,t)\|_{L^{\infty}(\Omega)}$ is bounded for $t\ge1$ by the comparison bound above, so the conclusion holds after enlarging $C$), and with
\[
\nu_S:=\frac{\alpha_0}{n+\alpha_0}\,\sigma\in(0,\sigma),
\]
gives a constant $C>0$, depending only on the data and on $\mathbf w^{*}$, such that
\begin{equation}\label{eq:deg-frozen}
\|z_i(\cdot,t)\|_{L^{\infty}(\Omega)}\le Ce^{-\nu_S t}\qquad(t\ge2,\ i\in\mathcal F).
\end{equation}
In case (A) with equality $u_2^{*}=v_4^{*}$ we have $\mathcal F=\{1,\cdots,6\}$, so that \eqref{eq:deg-frozen} already provides the desired decay of all six components. Assume henceforth $u_2^{*}\neq v_4^{*}$.

\smallskip
\emph{The remaining components.} As in the proof of Theorem~\ref{thm:main-convergence}, write
\[
\rho_1:=a_1\min\{u_1,v_1\}-J^{*}=a_1\min\{z_1,z_3\},\qquad
\rho_2:=a_2\min\{u_2,v_4\}-J^{*},
\]
the first equality holding because $u_1^{*}=v_1^{*}=J^{*}/a_1$. Since $1,3\in\mathcal F$, estimate \eqref{eq:deg-frozen} gives
\[
\|\rho_1(\cdot,t)\|_{L^{\infty}(\Omega)}\le a_1\bigl(\|z_1(\cdot,t)\|_{L^{\infty}(\Omega)}+\|z_3(\cdot,t)\|_{L^{\infty}(\Omega)}\bigr)\le Ce^{-\nu_S t}\qquad(t\ge2).
\]
In case (A), $\rho_2=a_2\min\{z_2,\ v_4^{*}-u_2^{*}+z_6\}$; here $|z_2|\le Ce^{-\nu_S t}$ by \eqref{eq:deg-frozen}, while $v_4^{*}-u_2^{*}+z_6=v_4-u_2^{*}\ge b_{m,6}-u_2^{*}=\frac{m}{a_2}-\frac{J^{*}}{a_2}=-\frac{1}{a_2}\bigl(J^{*}-m\bigr)\ge-C_Fb_{1,6}e^{-\sigma t}$  (here $v_4\ge b_{m,6}=\frac{m}{a_2}$ by \eqref{eq:box}, and $u_2^{*}=\frac{J^{*}}{a_2}$ in case (A)). Hence $\|\rho_2(\cdot,t)\|_{L^{\infty}(\Omega)}\le Ce^{-\nu_S t}$ as well. By \eqref{eq:dev-system} the pair $(z_5,z_6)$ solves exactly
\[
\partial_t\binom{z_5}{z_6}-\begin{pmatrix}D_5&0\\0&D_6\end{pmatrix}\Delta\binom{z_5}{z_6}
=\begin{pmatrix}-c_3&c_4\\c_3&-c_4\end{pmatrix}\binom{z_5}{z_6}+\binom{\rho_1}{-\rho_2},
\]
where the matrix is Metzler with $\mathbf 1^{\mathsf T}A=\mathbf 0$ and is irreducible, and where the mass defect satisfies $\bar z_5+\bar z_6=-\bar z_1=O(e^{-\nu_S t})$ by \eqref{eq:deg-frozen}. Lemma~\ref{lem:diag-decay}, applied after the time shift $t\mapsto t-2$ (so that $\|z(\cdot,2)\|_{L^{\infty}(\Omega)}$ is bounded in terms of the data and $\mathbf w^{*}$ only, by the comparison bound above), therefore yields $(z_5,z_6)\to U^\infty\in\ker A$ with $\mathbf 1^{\mathsf T}U^\infty=0$, hence $U^\infty=0$, at the exponential rate
\[
\|z_5(\cdot,t)\|_{L^{\infty}(\Omega)}+\|z_6(\cdot,t)\|_{L^{\infty}(\Omega)}\le Ce^{-\gamma t}\qquad(t\ge3)
\]
for every $0<\gamma<\min\{\lambda_1\min\{D_5,D_6\},\,c_3+c_4,\,\nu_S\}$, with the factor $e^{2\gamma}$ coming from the shift absorbed into $C$.
In case (B), $\rho_2=a_2\min\{u_2^{*}-v_4^{*}+z_2,\ z_6\}$; here $|z_6|\le Ce^{-\nu_S t}$ by \eqref{eq:deg-frozen}, while $u_2^{*}-v_4^{*}+z_2=u_2-v_4^{*}\ge b_{m,2}-v_4^{*}=\frac{m}{a_2}-\frac{J^{*}}{a_2}=-\frac{1}{a_2}\bigl(J^{*}-m\bigr)\ge-C_Fb_{1,2}e^{-\sigma t}$  (here $u_2\ge b_{m,2}=\frac{m}{a_2}$ by \eqref{eq:box}, and $v_4^{*}=\frac{J^{*}}{a_2}$ in case (B)), so again $\|\rho_2(\cdot,t)\|_{L^{\infty}(\Omega)}\le Ce^{-\nu_S t}$. The scalar $z_2$ solves $\partial_tz_2-D_2\Delta z_2=\rho_1-\rho_2$ with $\bar z_2=-\bar z_1=O(e^{-\nu_S t})$, and Lemma~\ref{lem:diag-decay} (the scalar case $A=0$, again after the time shift $t\mapsto t-2$) gives
\[
\|z_2(\cdot,t)\|_{L^{\infty}(\Omega)}\le Ce^{-\gamma t}
\quad\bigl(0<\gamma<\min\{\lambda_1D_2,\,\nu_S\},\ t\ge3\bigr).
\]

\smallskip
\emph{Conclusion.} In all cases, fixing any rate
\[
0<\gamma<\min\bigl\{\nu_S,\ \lambda_1D_2,\ \lambda_1\min\{D_5,D_6\},\ c_3+c_4\bigr\},
\]
which depends only on $a_i$, $c_j$, $\mathbf D$, $\Omega$ and on $\mathbf w^{*}$, the estimates above, together with the time-shifted applications of Lemma~\ref{lem:diag-decay}, yield a constant $C_0>0$, depending only on the data and on $\mathbf w^{*}$, such that
\[
\|z(\cdot,t)\|_{L^{\infty}(\Omega)}\le C_0e^{-\gamma t}\qquad(t\ge3).
\]
Indeed, for $t\ge2$ the frozen components are controlled by \eqref{eq:deg-frozen} (and $\gamma<\nu_S$), while the remaining components are covered by the two preceding displays. On the compact layer $0\le t\le3$ the solution is bounded and continuous, the bound depending in addition on $\mathbf w(\cdot,0)$ (Lemma~\ref{lem:bounded}). Consequently the finite constant
\[
C:=\max\left\{1,\ \frac{C_0}{\|z(\cdot,0)\|_{L^{\infty}(\Omega)}},\
\sup_{0\le t\le3}e^{\gamma t}\,\frac{\|z(\cdot,t)\|_{L^{\infty}(\Omega)}}{\|z(\cdot,0)\|_{L^{\infty}(\Omega)}}\right\},
\]
which is allowed to depend in addition on $\mathbf w(\cdot,0)$, gives \eqref{eq:thm2-formula} (if $z(\cdot,0)\equiv\mathbf0$ then $z\equiv\mathbf0$ and the estimate is trivial). The proof of Theorem~\ref{thm:main-convergence-exp} in the degenerate case is complete.

\begin{figure}[htbp]
	\begin{center}
		\includegraphics[width=0.98\textwidth]{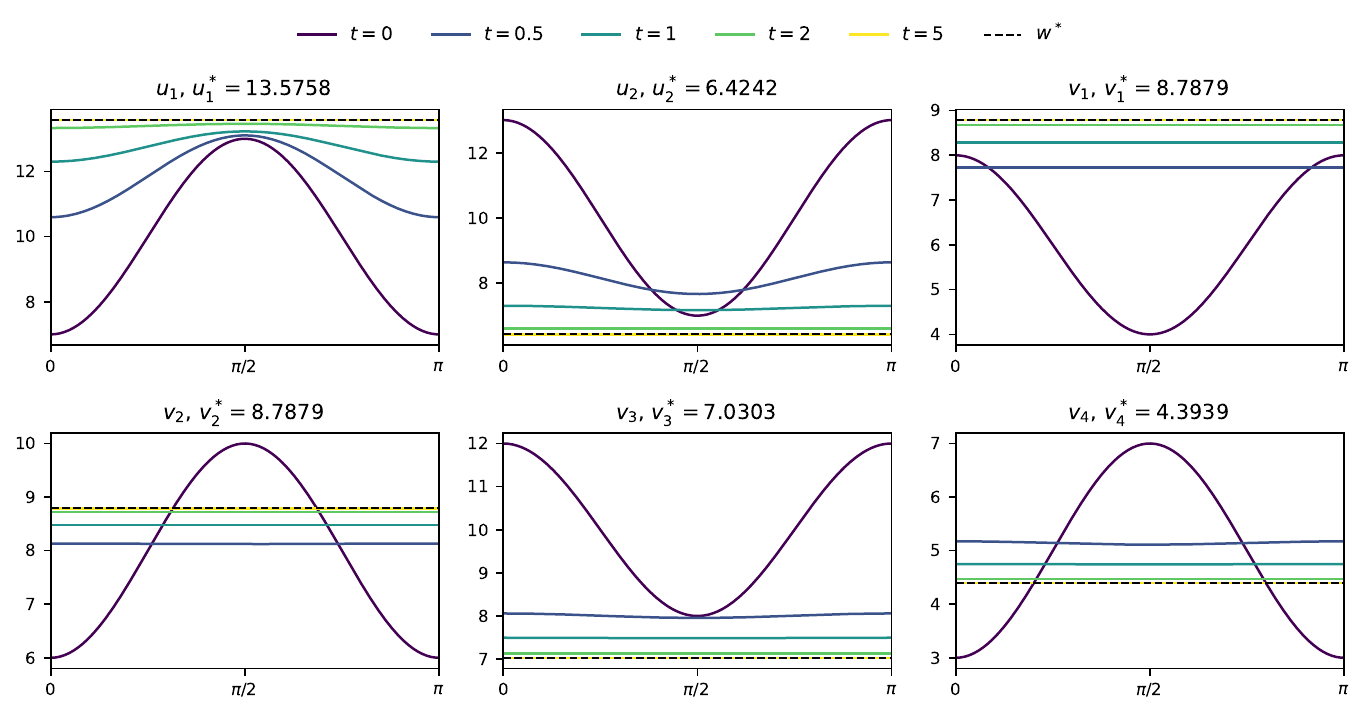}
		\caption{The numerical solution of (\ref{eq:ChFA-Model-XY-PDEs})--(\ref{eq:PDEs-Initial}) with the unequal diffusion coefficients (\ref{eq:num-diffusion}) converges uniformly to the equilibrium $\mathbf w^*=(13.5758,\ 6.4242,\ 8.7879,\ 8.7879,\ 7.0303,\ 4.3939)$.}
		\label{fig:num-conv}
	\end{center}
\end{figure}

\begin{figure}[htbp]
	\begin{center}
		\includegraphics[width=0.98\textwidth]{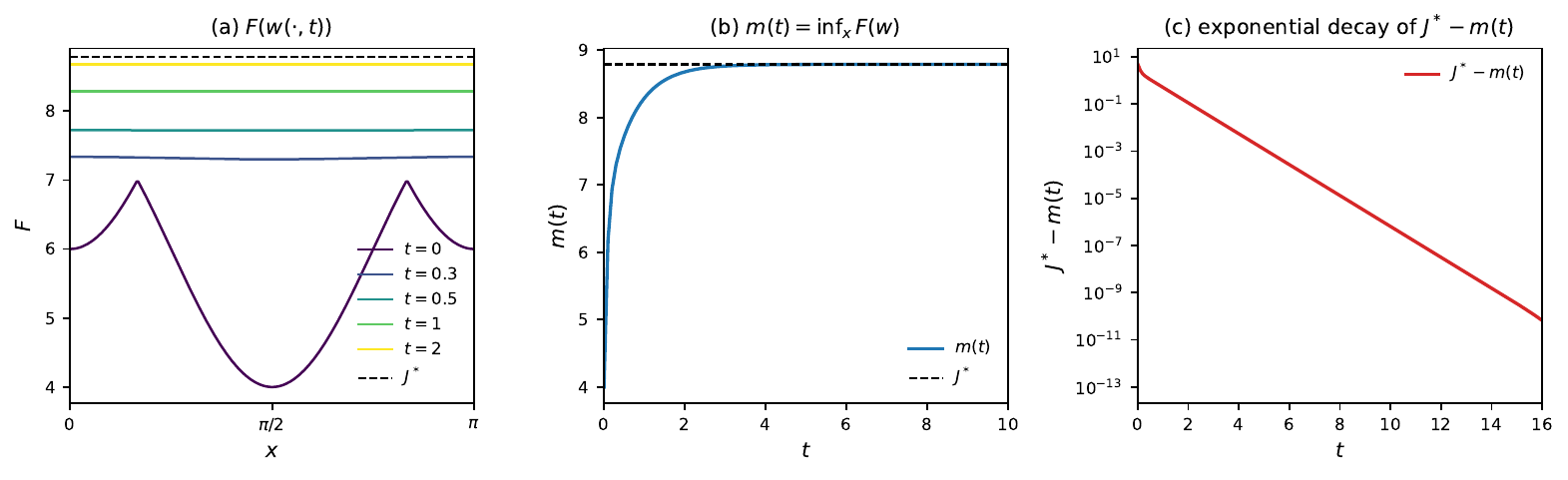}
		\caption{The weighted floor. (a) The spatial profile of $F(\mathbf w(\cdot,t))$ approaches the level $J^{*}$; (b) the floor $m(t)=\inf_xF(\mathbf w(\cdot,t))$ is non-decreasing and converges to $J^{*}$ from below; (c) the decay of $J^*-m(t)$ is exponential on the logarithmic scale, illustrating (\ref{eq:floor-conv}).}
		\label{fig:num-floor}
	\end{center}
\end{figure}

	\section{Numerical experiments}\label{sec:numerics}
 	
 	In this section we illustrate the theorems and the floor mechanism of Proposition~\ref{prop:contraction} by numerical experiments for system (\ref{eq:ChFA-Model-XY-PDEs})--(\ref{eq:PDEs-Initial}) on the one-dimensional domain $\Omega=[0,\pi]$ with \emph{unequal} diffusion coefficients. Following~\cite{Ding2024-JMAA}, we take the reaction rates
 	\[
 	(a_1,a_2,c_1,c_2,c_3,c_4)=(1,2,3,4,5,6)
 	\]
 	and the initial data
 	\begin{equation}\label{eq:num-initial}
 		\begin{aligned}
 			&\phi_1(x)=10-3\cos(2x),\qquad &&\phi_2(x)=10+3\cos(2x),\\
 			&\psi_1(x)=6+2\cos(2x),\qquad &&\psi_2(x)=8-2\cos(2x),\\
 			&\psi_3(x)=10+2\cos(2x),\qquad &&\psi_4(x)=5-2\cos(2x).
 		\end{aligned}
 	\end{equation}
   But in contrast to~\cite{Ding2024-JMAA}, where all six diffusion coefficients are equal to one, we choose
 	\begin{equation}\label{eq:num-diffusion}
 		(D_1,D_2,D_3,D_4,D_5,D_6)=(0.5,\,1.0,\,1.5,\,2.0,\,0.8,\,1.2).
 	\end{equation}
 	The conserved masses are $M_0=20$, $N_0=29$ and $P_0=25$.  The unique constant equilibrium is
 	\[
 	\begin{aligned}
	\mathbf w^*&=\frac1{33}(448,212,290,290,232,145)\\
	&=(13.5758,\ 6.4242,\ 8.7879,\ 8.7879,\ 7.0303,\ 4.3939),
	\end{aligned}
 	\]
 	which is the same constant as in the equal-diffusion case of~\cite{Ding2024-JMAA}, since the equilibrium is determined by the reaction and the conservation laws only, and does not depend on the diffusion coefficients. The equilibrium flux is 
 	$
 	J^*=a_1\min\{u_1^*,v_1^*\}=8.7879.
 	$

The numerical scheme is as follows. The interval $[0,\pi]$ is divided into $256$ cells and the six unknowns are located at the cell centres. The diffusion is treated implicitly, the resulting tridiagonal systems being solved by the Thomas algorithm, the reaction is advanced explicitly, and the two are combined in an implicit--explicit Euler step with $\Delta t=0.02$; the no-flux condition is realized by reflecting the stencil at the two endpoints, and the discrete masses are evaluated as cell averages. 
 	
 	Figure~\ref{fig:num-conv} displays the six components at the times $t=0,\,0.5,\,1,\,2,\,5$: each spatial profile flattens and converges to its constant equilibrium value (dashed line), in agreement with Theorem~\ref{thm:main-convergence}.  
 		
 	Figure~\ref{fig:num-floor} illustrates the behaviour of the weighted floor. Panel (a) shows the spatial profile of $F(\mathbf w(\cdot,t))$ at $t=0,\,0.3,\,0.5,\,1,\,2$: the plotted profiles approach the constant level $J^*$. Panel (b) shows the floor value $m(t)=\inf_{x}F(\mathbf w(\cdot,t))$ as a function of time: starting from $m(0)=4$, it is non-decreasing (Lemma~\ref{lem:floor-increasing}) and approaches $J^*$ from below, never exceeding it (Lemma~\ref{lem:cons-upper} applied to the spatial mean, using the concavity of $F$). Panel (c) displays $J^*-m(t)$ on a logarithmic scale: an approximately linear trend is consistent with  the exponential upper bound in (\ref{eq:floor-conv}), and the exponential rate in~\eqref{eq:thm2-formula} in Theorem~\ref{thm:main-convergence-exp}.

\section{Conclusions}\label{sec:conclusions}

We have proven  that, for a six-species conservative reaction--diffusion system with a $\min$-type nonlinearity, the positive constant equilibrium $\mathbf w^*$ is globally attractive for every choice of positive diffusion coefficients $D_1,\cdots,D_6$: every solution converges to $\mathbf w^*$ uniformly in space and exponentially in time. This removes the equal-diffusion assumption imposed in~\cite{Ding2024-JMAA}, and shows that the long-time limit is determined by the reaction and the conserved masses alone, independently of the magnitudes of the individual diffusivities.

Two features deserve emphasis. First, the proof is built around a single intrinsic scalar, the common floor, whose monotonicity is inherited from the structure of the system. Second, the contraction is quantitative, yielding an explicit geometric decay that depends on the data only through elementary constants. Several questions remain open: it would be of interest to allow space- or time-dependent diffusion coefficients, to treat reaction networks containing more than one independent conservation loop, and to describe more precisely how the convergence rate depends on the ratio $\max_kD_k/\min_kD_k$ of the diffusion coefficients.

\section*{ Declaration of generative AI in scientific writing}

The authors acknowledge DeepSeek-V4-Pro for checking  proof, carrying out numerical experiments  and polishing the English of this paper.


\bibliographystyle{elsarticle-num}
\bibliography{AMM2026}

\appendix
\section{Proof of Lemma~\ref{lem:diag-decay}}\label{app:proof-diag-decay}

In the merely convergent case, all variation-of-constants estimates below may be started at a fixed positive time $t_*>0$. The forcing is bounded on compact time intervals separated from zero by its classical-solution representation, and is bounded on the tail by its assumed convergence. Thus no bound at $t=0$ is required for that case. When $N=1$ and $A=0$, the stable constant-mode subspace in Step~2 is trivial and its estimate is omitted.
\paragraph{1. Non-constant modes}
Let $\{\phi_k\}_{k\ge0}$ be the orthonormal basis of $L^2(\Omega)$ formed by the Neumann eigenfunctions of $-\Delta$, so that $-\Delta\phi_k=\lambda_k\phi_k$ with $0=\lambda_0<\lambda_1\le\lambda_2\le\cdots$ and $\lambda_k\to\infty$. Expand
\[
\begin{aligned}
U(\cdot,t)=\sum_{k\ge0}a_k(t)\phi_k,  \qquad
\delta(\cdot,t)=\sum_{k\ge0}\delta_k(t)\phi_k,\qquad a_k(t),\,\delta_k(t)\in\mathbb R^{N}.
\end{aligned}
\]
Since $D$ is diagonal the modes decouple, and each amplitude satisfies the finite \mbox{}dimensional system
\begin{equation}\label{eq:mode-ode}
\dot a_k=M_ka_k+\delta_k(t),\qquad M_k:=A-\lambda_kD.
\end{equation}
Write $\|y\|_1:=\sum_i|y_i|$ for $y\in\mathbb R^{N}$. Each $M_k$ is Metzler, because $A$ is and subtracting the diagonal matrix $\lambda_kD$ does not change the off-diagonal entries; hence $e^{M_kt}\ge0$ and $|e^{M_kt}y|\le e^{M_kt}|y|$ componentwise for $t\ge0$. Moreover the column sums of $M_k$ are
\[
 \begin{aligned}
\mathbf 1^{\mathsf T}M_k&=\mathbf 1^{\mathsf T}A-\lambda_k\mathbf 1^{\mathsf T}D=-\lambda_k(d_1,\cdots,d_N)\\
&\le-\lambda_k\underline d\,\mathbf 1^{\mathsf T}\ \ \text{(componentwise)},\qquad \underline d:=\min_id_i>0,
\end{aligned}
\]
 Since $e^{M_kt}y\ge0$ whenever $y\ge0$, on the nonnegative orthant the $\ell^1$-norm coincides with the linear functional $\mathbf 1^{\mathsf T}(\cdot)$, which is smooth, so that the differentiation below is legitimate at every $t\ge0$; hence, for $y\ge0$, 
\[
\frac{d}{dt}\|e^{M_kt}y\|_1=\mathbf 1^{\mathsf T}M_k\,e^{M_kt}y\le-\lambda_k\underline d\,\|e^{M_kt}y\|_1.
\]
So   $\|e^{M_kt}y\|_1\le e^{-\lambda_k\underline d\,t}\|y\|_1$, and by the componentwise inequality the same holds for every $y\in\mathbb R^{N}$. All norms on $\mathbb R^{N}$ being equivalent, there is a constant $c_N\ge1$ with $|e^{M_kt}y|\le c_Ne^{-\lambda_k\underline d\,t}|y|\le c_Ne^{-\mu t}|y|$ for all $k\ge1$ and $t\ge0$, where $\mu:=\lambda_1\underline d$. The variation-of-constants formula applied to (\ref{eq:mode-ode}) yields
\[
|a_k(t)|\le c_Ne^{-\mu t}|a_k(0)|+c_N\int_0^te^{-\mu(t-s)}|\delta_k(s)|\,\mathrm ds,\qquad k\ge1 .
\]
By Bessel's inequality $\sum_{k\ge0}|\delta_k(s)|^{2}\le\|\delta(\cdot,s)\|_{L^2(\Omega)}^{2}$, so squaring, summing over $k\ge1$ and using Minkowski's inequality together with Parseval's identity gives, with $\Delta(t):=\bigl(\sum_{k\ge1}|a_k(t)|^{2}\bigr)^{1/2}$,
\[
\Delta(t)\le c_Ne^{-\mu t}\Delta(0)+c_N\int_0^te^{-\mu(t-s)}\|\delta(\cdot,s)\|_{L^2(\Omega)}\,\mathrm ds .
\]
If $\|\delta(\cdot,t)\|_{L^\infty}\le C_\delta e^{-\nu t}$ (hence $\|\delta(\cdot,t)\|_{L^2}\le\sqrt{|\Omega|}C_\delta e^{-\nu t}$), the integral is $O\bigl(te^{-\min\{\mu,\nu\}t}\bigr)$, and for every $\gamma<\min\{\mu,\nu\}$ there is $c_\gamma$ with
\[
\Delta(t)\le c_\gamma e^{-\gamma t}\bigl(\|U(\cdot,0)\|_{L^2(\Omega)}+C_\delta\bigr),\qquad t\ge0 .
\]
If only $\|\delta(\cdot,t)\|_{L^\infty}\to0$ is assumed, the same formula still gives $\Delta(t)\to0$: splitting the integral at $t/2$, and using $\sup_{s\ge t/2}\|\delta(\cdot,s)\|_{L^2(\Omega)}\to0$ together with the uniform bound on $\delta$, leaves two terms, each of which tends to $0$.

\paragraph{2. Constant mode}
For $k=0$ we have $M_0=A$. Let $v$ span $\ker A$ (one-dimensional by assumption); since zero is a one-fold eigenvalue with left eigenvector $\mathbf 1^{\mathsf T}$, the right and left eigenvectors are not orthogonal, i.e.\ $\mathbf 1^{\mathsf T}v\ne0$, and we may normalize $\mathbf 1^{\mathsf T}v=1$. Put
\[
U^{\infty}:=M_\infty v\in\ker A ,
\]
which is the unique element of $\ker A$ with $\mathbf 1^{\mathsf T}U^{\infty}=M_\infty$. Let $\Pi y:=(\mathbf 1^{\mathsf T}y)v$; then $\mathbb R^{N}=\ker A\oplus H$ with $H:=\ker\Pi=\{y:\mathbf 1^{\mathsf T}y=0\}$, and both summands are invariant under $A$ ($A$ vanishes on $\ker A$, while $\mathbf 1^{\mathsf T}Ay=\mathbf 0$ for every $y$). Since $\phi_0=|\Omega|^{-1/2}$,
\[
\Pi a_0(t)=\bigl(\mathbf 1^{\mathsf T}a_0(t)\bigr)v=|\Omega|^{1/2}M(t)\,v\ \longrightarrow\ |\Omega|^{1/2}M_\infty v=|\Omega|^{1/2}U^{\infty},
\]
the last equality because $U^{\infty}$ is constant in $x$ and $\phi_0=|\Omega|^{-1/2}$. The component $y_0:=(I-\Pi)a_0$ lies in $H$ and, using $A\Pi a_0=0$ and $\Pi(Ay_0)=(\mathbf 1^{\mathsf T}Ay_0)v=0$, satisfies
\[
\dot y_0=(I-\Pi)(Ay_0+\delta_0)=Ay_0+(I-\Pi)\delta_0 .
\]
The spectrum of $A|_H$ is the non-zero spectrum of $A$, so $A|_H$ is Hurwitz with spectral gap $\kappa_0>0$ as defined in the statement, and for each $0<\kappa_0'<\kappa_0$ there is an inner-product norm $\|\cdot\|_P$ on $H$, depending on $\kappa_0'$, in which the following inequality holds (using the upper Dini derivative at zero):
\[
\frac{d}{dt}\|y_0\|_P\le-\kappa_0'\|y_0\|_P+C_P|\delta_0(t)|,\qquad |\delta_0(t)|\le\|\delta(\cdot,t)\|_{L^2(\Omega)} .
\]
Gronwall's inequality gives $\|y_0(t)\|\le c_\gamma e^{-\gamma t}\bigl(\|y_0(0)\|+C_\delta\bigr)$ for every $\gamma<\min\{\kappa_0,\nu\}$ when $\delta$ decays like $e^{-\nu t}$ (the constant being linear in the data, as will be used below), and $\|y_0(t)\|\to0$ when merely $\|\delta(\cdot,t)\|_{L^\infty}\to0$. Combined with the corresponding bound for $|M(t)-M_\infty|$, with Step~1 and with Parseval's identity, this proves $\|U(\cdot,t)-U^{\infty}\|_{L^2(\Omega)}\le C_\gamma e^{-\gamma t}$ for every $\gamma<\gamma^{*}=\min\{\mu,\kappa_0,\nu\}$ (and $\|U(\cdot,t)-U^{\infty}\|_{L^2}\to0$ in the merely convergent case).

\paragraph{3. Uniform convergence}
Set $V:=U-U^{\infty}$; it solves $\partial_tV-D\Delta V=AV+\delta$ with homogeneous Neumann data, so that for $0<\sigma\le1$
\[
V(\cdot,t)=e^{(D\Delta+A)\sigma}V(\cdot,t-\sigma)+\int_{t-\sigma}^{t}e^{(D\Delta+A)(t-s)}\delta(\cdot,s)\,\mathrm ds .
\]
The Neumann heat semigroup is contractive on $L^\infty(\Omega)$ and $A$ is a bounded matrix, so $\|e^{(D\Delta+A)\sigma}\|_{\mathcal L(L^\infty)}\le C$ for $0\le\sigma\le1$; moreover analyticity together with elliptic regularity and Sobolev embedding on the smooth bounded domain provides an $L^2\to L^\infty$ smoothing bound $\|e^{(D\Delta+A)\sigma}\|_{\mathcal L(L^2,L^\infty)}\le C\sigma^{-\theta}$ for some $\theta>0$ depending only on the dimension. Taking $\sigma=\frac12$ in the first term and estimating the integral term in $L^\infty$ gives, for $t\ge1$,
\[
\|V(\cdot,t)\|_{L^\infty(\Omega)}\le C\Bigl(\|V(\cdot,t-\tfrac12)\|_{L^2(\Omega)}+\sup_{s\in[t-1/2,t]}\|\delta(\cdot,s)\|_{L^\infty(\Omega)}\Bigr) .
\]
Inserting the $L^2$ exponential decay of Steps~1--2 yields $\|U(\cdot,t)-U^{\infty}\|_{L^\infty(\Omega)}\le C'_\gamma e^{-\gamma t}$ for $t\ge1$ whenever $\delta$ decays exponentially, and $\|U(\cdot,t)-U^{\infty}\|_{L^\infty(\Omega)}\to0$ in the merely convergent case. In particular $U(\cdot,t)\to U^{\infty}$ uniformly on $\bar\Omega$, which proves the lemma.

\end{document}